\documentclass[11pt,letterpaper]{article}
\usepackage[T1]{fontenc}
\usepackage[utf8]{inputenc}
\usepackage[margin=1in]{geometry}
\usepackage{amsmath,amssymb,amsthm}
\usepackage{newtxtext,newtxmath}
\usepackage{microtype}
\usepackage{bm}
\usepackage{graphicx}
\usepackage[noend,ruled,vlined,linesnumbered]{algorithm2e}
\usepackage{longtable,array,booktabs,multirow,rotating,pdflscape}
\usepackage{comment}
\usepackage{xcolor}
\usepackage{natbib}
\usepackage{xurl}
\usepackage[unicode,hidelinks]{hyperref}
\DeclareUnicodeCharacter{2010}{-}
\bibpunct[, ]{(}{)}{,}{a}{}{,}

\newtheorem{lemma}{Lemma}
\newtheorem{proposition}{Proposition}
\newtheorem*{repeatproposition}{Proposition~\ref{prop:cr-unit-decrease}}
\hypersetup{
  pdftitle={A Combinatorial Branch-and-bound Algorithm for the Bin Packing and Cutting Stock Problems},
  pdfauthor={Renan F. F. da Silva, Vinicius L. de Lima, Rafael C. S. Schouery, Jean-François Côté, Manuel Iori},
  pdfsubject={Bin packing and cutting stock; combinatorial branch-and-bound},
  pdfkeywords={Bin Packing, Cutting Stock, Combinatorial Branch-and-bound, Lagrangian Relaxation, Variable Fixing}
}
\newcommand{\UB}{\textit{UB}}
\newcommand{\LB}{\textit{LB}}
\newcommand{\maxin}{\delta_{\text{in}}^u}
\newcommand{\minin}{\delta_{\text{in}}^\ell}
\newcommand{\maxout}{\delta_{\text{out}}^u}
\newcommand{\minout}{\delta_{\text{out}}^\ell}
\newcommand{\Spart}{S_\text{partial}}
\newcommand{\Ibar}{\overline{I}}
\newcommand{\dbar}{\overline{d}}
\newcommand{\thetaint}{\theta_\text{int}}
\newcommand{\Vp}{\mathcal{V}'}
\newcommand{\Vpp}{\mathcal{V}''}
\newcommand{\Aind}{\mathcal{A}(\Vp)}
\newcommand{\vpi}{\overline{\pi}}
\newcommand{\cvw}{\overline{c}_{vw}^{\vpi}}
\newcommand{\vbeta}{\overline{\beta}}
\newcommand{\tbeta}{\widehat{\beta}}

\newcommand{\vcr}{\overline{\varphi}^{\mathrm{CR}}}

\newcommand{\vlr}{\overline{\varphi}^{\mathrm{LR}}}

\title{A Combinatorial Branch-and-bound Algorithm for the Bin Packing and Cutting Stock Problems}

\author{\begin{minipage}{\dimexpr\textwidth-2\tabcolsep\relax}
\centering
\normalsize
Renan F. F. da Silva\textsuperscript{1},
Vinicius L. de Lima\textsuperscript{2},
Rafael C. S. Schouery\textsuperscript{1},\\[0.3em]
Jean-François Côté\textsuperscript{3},
Manuel Iori\textsuperscript{4}\\[0.8em]
\small
\textsuperscript{1}Institute of Computing, University of Campinas, Campinas, Brazil\\
\textsuperscript{2}Middle Mile Science, Amazon, Bellevue, USA\\
\textsuperscript{3}Faculte des Sciences de l'administration, Universite Laval, Canada\\
\textsuperscript{4}DISMI, University of Modena and Reggio Emilia, Reggio Emilia, Italy
\end{minipage}}
\date{}
\begin{document}
\maketitle
\begin{abstract}
Cutting and Packing Problems are fundamental in manufacturing and logistics. The Cutting Stock Problem (CSP) seeks to optimize material cutting, while the Bin Packing Problem (BPP) aims to pack items into a minimum number of bins. Although the strongest exact algorithms for the BPP in the 1990s were combinatorial branch-and-bound (CB\&B) methods, recent state-of-the-art algorithms for both problems have relied primarily on branch-and-price (B\&P) and other LP-based approaches that depend on general-purpose linear or mixed-integer programming solvers. This paper revisits the CB\&B paradigm through an open-source, standalone, and numerically safe algorithm based on a satisfiability arc-flow formulation for the BPP and CSP\@. The proposed algorithm solves a sequence of feasibility problems for a fixed number of bins and combines dual feasible functions, preprocessing, primal heuristics derived from Lagrangian solutions and the Consistent Neighborhood Search metaheuristic, circulation-based infeasibility tests, and a Lagrangian relaxation solved by a specialized network simplex algorithm with row generation. It also incorporates combinatorial and reduced-cost arc-fixing techniques. Computational experiments show that the proposed solver substantially outperforms previous CB\&B algorithms and achieves competitive performance with recent B\&P methods on several benchmark classes. However, the challenging SSTriplets instances remain largely unsolved.
\end{abstract}


\section{Introduction}\label{sec:introduction}
The \emph{Cutting Stock Problem}~(CSP) and the \emph{Bin Packing Problem}~(BPP) are two classical combinatorial optimization problems with a wide range of applications in manufacturing, logistics, and resource allocation (see, e.g.,~\citealp{Hessler2022} and~\citealp{Martin_2023}). In the CSP, we are given a set $I$ of item types, each with a length $s_i$ and a demand $d_i$, and the goal is to cut copies of these item types from stock rolls of length $L$, satisfying all demands while minimizing the number of stock rolls used. In the BPP, we are given a set of items, each with a weight, and the goal is to pack them into identical bins of capacity $L$ without exceeding the bin capacity, while minimizing the number of bins used.

Although the CSP typically refers to cutting stock rolls and the BPP to packing items, the two problems are closely related from a mathematical modeling perspective. In particular, the BPP can be seen as a special case of the CSP in which each item has unit demand. Due to their computational complexity and practical relevance, both problems have been extensively studied in the literature, giving rise to a wide range of exact and heuristic approaches.

A widely used approach to developing exact algorithms is to formulate these two problems as Mixed-integer Linear Programs (MILPs) and solve the resulting models using Branch-and-bound (B\&B) algorithms, which recursively partition the solution space through a branching tree while computing bounds to prune subproblems. In the MILP context, these bounds are typically obtained by solving Linear Programming (LP) relaxations. Successful LP-based approaches often rely either on general-purpose MILP solvers, which take the complete mathematical formulation as input, or on Branch-and-price (B\&P) algorithms, which integrate B\&B, column generation, and general-purpose LP solvers to handle formulations with a large number of variables. This dependence on well-established MILP and LP solvers may limit the practical applicability of these B\&B algorithms, as their implementation relies heavily on external software whose internal procedures are highly sophisticated and often opaque. Moreover, when commercial solvers are used, licensing costs may become an additional obstacle.

In this work, we consider a subclass of the B\&B family, known as Combinatorial Branch-and-bound (CB\&B), that does not rely on LP or MILP solvers. We introduce a CB\&B algorithm for the CSP and BPP, focusing on an approach that has received limited attention in the recent literature. The algorithm is open-source and standalone, and its bounding routines do not rely on floating-point arithmetic, making it suitable for settings in which dependence on external optimization solvers is undesirable, restricted, or impractical. The proposed algorithm outperforms previous CB\&B methods and attains results that are competitive with state-of-the-art LP-based algorithms on several benchmark classes from the BPP Library (BPPLib, \citealp{Delorme_2018}). This is especially notable because our algorithm operates without the strong lower bounds typically provided by LP relaxations.

This performance results from the integration of several complementary techniques, including a satisfiability arc-flow formulation, preprocessing procedures, dual feasible functions, a circulation relaxation (CR), a Lagrangian relaxation (LR), combinatorial and reduced-cost-based bound-tightening procedures, and primal heuristics derived from both Lagrangian solutions and a Consistent Neighborhood Search metaheuristic. Among these components, the interaction between LR and the bound-tightening procedures is particularly important. Although LR can yield strong theoretical bounds, its solution by subgradient optimization may suffer from slow and unstable convergence. In our algorithm, this limitation is mitigated by solving a strong subproblem efficiently and, more importantly, by repeatedly tightening arc bounds and eliminating infeasible regions. This produces a smaller and tighter network, stabilizing the subgradient process and allowing the LR to consistently provide strong bounds.

The remainder of this article is organized as follows. Section~2 reviews the related literature. Section~3 introduces the CB\&B framework, including the initial and primal heuristics, preprocessing rules, the satisfiability arc-flow formulation, the CR and LR, and the branching rule. Section~4 describes the subgradient method used to solve our LR and the numerical safeguards adopted in this component. Section~5 presents the network reduction, arc-fixing, and bound-tightening techniques used during the search. Section~6 reports computational results on benchmark instances from the literature. Section~7 presents concluding remarks and future research directions. The appendices provide additional details on the network construction, flow subroutines, potential selection for reduced-cost bound tightening, and sensitivity analyses.

\section{Literature Review}\label{sec:literature-review}
Research on the CSP and BPP is closely related. The main distinction is that algorithms specifically developed for the CSP are, in principle, better suited to handling instances with high item demands. The most recent survey covering both problems is provided by~\citet{Delorme_2016}; however, significant progress has been made in the development of exact approaches since its publication. In what follows, we present an overview of the most relevant results. For simplicity, we refer to all these results as pertaining to the BPP\@.

For some decades, the best exact algorithms for the BPP were CB\&B algorithms. To the best of our knowledge, the first work using CB\&B for the BPP was~\citet{Eilon_1971}, which uses an enumeration process that assigns (resp. excludes) an item to (resp. from) a bin. Later, \citet{Martello_1990} proposed an algorithm called MTP that uses improved lower bounds, reduction procedures, and better heuristics. MTP became a standard tool for the exact solution of the BPP, partly because its code was made publicly available. Some years later, \citet{Scholl_1997} proposed another highly successful CB\&B algorithm for the BPP, BISON\@. They adopted some of the most powerful tools from MTP, enhanced them with new lower bounds, and incorporated emerging techniques such as tabu search. At each CB\&B node, BISON branching scheme selects from a candidate list a pattern that contains the largest remaining item, where a pattern is a subset of items that fit within a bin. The candidate pattern list is reduced by applying MTP reductions. Altogether, these techniques enable BISON to achieve a better performance than MTP on several instances\@.

Subsequently, \citet{Korf_2002} introduced Bin Completion, a CB\&B method featuring a branching scheme also based on pattern enumeration. This algorithm, along with later enhancements~\citep{Korf_2003, Schreiber_2013}, incorporates specific item ordering criteria in the branching process, applies MTP dominance rules, and generates patterns on demand. These solvers are particularly effective when item lengths fall within the range $[1, kL]$, for some $0 < k < 1$~\citep[see][]{Schreiber_2013}. However, they do not perform well on several benchmark instances from the BPPLib. Unfortunately, Bin Completion and subsequent solvers have not been directly compared with BISON\@. Another CB\&B algorithm was implemented and made publicly available by~\citet{Lysgaard_2004}, as part of their exact algorithm for the vehicle routing problem.

Since then, to the best of our knowledge, no new CB\&B algorithm has been developed for the BPP, and the best exact algorithms proposed have been based on LP. The two main MILP formulations for the BPP are the Set Covering Formulation (SCF) and the Arc-flow Formulation (AFF), both of which have strong LP relaxations. The SCF was proposed by~\citet{Kantorovich_1951} and~\citet{Gilmore_1961} (see~\citealp{Uchoa_2026} for more details). The AFF (recently surveyed by \citealp{Lima_2022_AFF}) was first formally presented and tested by~\citet{Carvalho_1999}, although its roots can be traced back to the seminal works of~\citet{Shapiro_1968} and~\citet{Wolsey_1977}.

The SCF has exponential size, whereas the AFF decomposes the SCF patterns into arcs, yielding a pseudopolynomial-size formulation. Another relevant formulation is the DP-flow model of~\citet{Cambazard_2010}, a flow model based on the classical dynamic programming algorithm for the knapsack problem. Since these formulations involve many variables, they are typically solved within a B\&P framework, as in state-of-the-art algorithms such as those of~\citet{Loti_2023} and~\citet{Silva_2025}. In this framework, the LP relaxation at each B\&B node is solved by column generation over a restricted master problem.

An instance satisfying \( z_\text{ILP} = \lceil z_\text{LP} \rceil \), where \( z_\text{ILP} \) is the optimal value of the ILP model and \( z_\text{LP} \) is the optimal value of the SCF linear relaxation, is said to satisfy the Integer Round-up Property (IRUP\@). A well-known conjecture for the BPP is the \emph{Modified Integer Round-up Property} (MIRUP) (see, e.g.,~\citealp{Scheithauer_1995}), which states that every instance satisfies \( z_\text{ILP} \leq \lceil z_\text{LP} \rceil + 1 \). This conjecture also extends to the AFF and DP-flow relaxations. Moreover, primal heuristics based on these strong relaxations often quickly find a solution \( \mathcal{S} \) of value \( z(\mathcal{S}) \leq \lceil z_\text{LP} \rceil + 1 \). Thus, once such a solution is found, the main remaining difficulty is deciding whether the instance is IRUP\@. Effective exact algorithms for the BPP must therefore combine strong primal heuristics, which are especially important for IRUP instances, with mechanisms for strengthening lower bounds, which are crucial for proving optimality for non-IRUP instances.

Recent state-of-the-art algorithms address these challenges within B\&P\@. Primal solutions are typically obtained by solving restricted master problems with integrality constraints or by using dedicated diving, relax-and-fix, or constrained relax-and-fix heuristics~\citep{Pessoa_2020,Loti_2023,Silva_2025}. Lower bounds are strengthened through cutting planes, such as Chvátal--Gomory cuts, Subset-row cuts, and more general rank-1 cuts~\citep{Belov_2006,Wei_2020,Pessoa_2020,Baldacci_2024,Silva_2025}, as well as through branching schemes tailored to the SCF, including branching on original variables and Ryan--Foster-type schemes~\citep{Belov_2006,Wei_2020,Baldacci_2024,Silva_2025}.

Several works also reduce formulation size. For arc-flow formulations, graph compression, meet-in-the-middle and reflect approaches reduce the network while preserving the relevant set of patterns~\citep{Brandao_2016,Cote_2018,Delorme_2020}. More recent B\&P algorithms also use variable fixing and reduced-cost fixing to remove variables or arcs that cannot appear in improving solutions~\citep{Loti_2023,Silva_2025}.

Commercial solvers typically rely on floating-point arithmetic and feasibility tolerances, and therefore do not provide exact numerical guarantees. Consequently, algorithms that rely solely on MILP solvers for bounding are not numerically safe. Some recent works introduce techniques to overcome these issues~\citep{Baldacci_2024,Silva_2025}.

Finally, \citet{Delorme_2016} proposed the Augmented IRUP (AI) and Augmented non-IRUP (ANI) instance classes, which challenged exact solvers when introduced and have guided recent advances in exact methods over the last decade. Very recently, \citet{Silva_2026_AI_ANI} showed that these families have additional structure that can be exploited by specialized combinatorial algorithms, yielding polynomial-time algorithms for the AI class and pseudopolynomial-time algorithms for the ANI class.

\section{Combinatorial Branch-and-bound Algorithm}\label{sec:combinatorial-branch-and-bound-algorithm}
This section provides an overview of our CB\&B algorithm for the CSP, whose pseudocode is shown in Algorithm~\ref{alg::cbb}. The algorithm begins by computing a lower bound ($\LB$) and an upper bound ($\UB$) in Lines~\ref{algline:cbb-dff}--\ref{algline:cbb-initial-heuristics}. If these values differ, a search procedure is employed to close the resulting gap. A key challenge is that our algorithm relies on an LR, which requires a fixed number of bins to achieve reasonable convergence. To address this, our CB\&B framework solves a sequence of satisfiability problems. Specifically, Line~\ref{algline:cbb-set-k} sets \( K = \LB \), and the inner loop checks whether there exists a feasible solution to the CSP using exactly \( K \) bins. Any such solution has a total waste equal to \( KL - \sum_{i \in I} d_i s_i \). For simplicity in handling this waste, Line~\ref{algline:cbb-create-instance} represents it using a dummy item type of unit length. That is, we construct a modified instance \( I' \) by introducing a dummy item type so that the total volume becomes exactly \( K L \). Under this construction, a solution for $I'$ with $K$ bins (if it exists) is a perfect packing solution (i.e., it has no waste). Moreover, every solution to \( I' \) can be easily converted into a solution to \( I \).

This satisfiability problem is modeled using a Satisfiability Arc-flow Formulation~(SAT-AFF), created in Line~\ref{algline:cbb-create-sataff}, and solved by a CB\&B algorithm that incorporates several lower bounds, including CR and LR, as well as combinatorial arc-bound tightening techniques and Lagrangian-based heuristic methods. These procedures are applied in Lines~\ref{algline:cbb-comb-tightening}--\ref{algline:cbb-lr}. If the current node is detected to be infeasible, it is pruned in Line~\ref{algline:cbb-infeasible}, and the search continues with the next node. If a solution with \( K \) bins is found, the CB\&B algorithm terminates immediately. If neither of these two conditions holds, branching is performed in Line~\ref{algline:cbb-branch}, generating two subproblems that are added to a stack of pending nodes.

Finally, once the inner loop terminates, $\LB$ and $\UB$ are updated, and the procedure is repeated while $\LB < \UB$. The following sections present our preprocessing strategies, initial heuristics, dual feasible functions, CR, LR, and branching scheme. All arc-bound tightening techniques, including those based on CR and LR, are discussed in Section~\ref{sec:network-reduction-and-bound-tightening}.

\begin{algorithm}[htb!]
    \setlength{\parskip}{0pt}
    \renewcommand{\baselinestretch}{1}\selectfont
    
    Compute dual feasible functions to obtain a lower bound $\LB$ (Section~\ref{sec:dual-feasible-function-bounds})\label{algline:cbb-dff}

    Compute initial heuristics to obtain an upper bound $\UB$ (Section~\ref{sec:initial-upper-bound-heuristics})\label{algline:cbb-initial-heuristics}

    \While{$\LB \neq \UB$}{

        Let $K = \LB$ and create an instance $I'$ from the original instance $I$, by adding a dummy item type $\varepsilon$ with length $1$ and demand $d_{\varepsilon} = K L - \sum_{i \in I} d_i s_i$\label{algline:cbb-set-k}\label{algline:cbb-create-instance}

        Apply preprocessing techniques to $I'$ (Section~\ref{sec:preprocessing-rules})\label{algline:cbb-preprocessing}
        
        Create the SAT-AFF for $I'$ (Section~\ref{sec:satisfiability-arc-flow-formulation}) and add it to the stack $\mathcal{Q}$ as a B\&B node\label{algline:cbb-create-sataff}

        $\textit{IsFeasible} \leftarrow False$
        
        \While{$\mathcal{Q}$ is not empty}{
            Get the node $X$ at the top of $\mathcal{Q}$ and remove it from $\mathcal{Q}$

            Apply the following strategies in order, restarting from the first one whenever arcs are fixed. Stop if \(X\) is proven feasible or infeasible, or if no more arcs can be fixed:\label{algline:cbb-processing-start}
            
            \quad \textbullet~Combinatorial arc-bound tightening techniques (Sections~\ref{sec:basic-network-fixing-rules}--\ref{sec:bound-propagation})\label{algline:cbb-comb-tightening}

            \quad \textbullet~Circulation Relaxation (Section~\ref{sec:circulation-relaxation-of-sat-aff}) and its bound tightening (Section~\ref{sec:circulation-relaxation-bound-tightening})\label{algline:cbb-cr}
            
            \quad \textbullet~Lagrangian Relaxation (Sections~\ref{sec:lagrangian-relaxation-of-sat-aff} and~\ref{sec:solving-the-lagrangian-relaxation}), derived bound tightening (Section~\ref{sec:reduced-cost-bound-tightening}), and primal heuristics (Section~\ref{sec:primal-heuristics-from-lagrangian-solutions})\label{algline:cbb-lr}

            \lIf{X is infeasible}{\textbf{continue}\label{algline:cbb-infeasible}\label{algline:cbb-continue}}

            \If{a solution with $K$ bins for $I'$ was found}{\label{algline:cbb-solution-found}
                Update the incumbent solution
                
                $\textit{IsFeasible} \leftarrow True$
                
                \textbf{break}
            }

            Get the average primal solution $\overline{\varphi}^{\mathrm{avg}}$ (Section~\ref{sec:solving-the-lagrangian-relaxation})\label{algline:cbb-fractional}

            Branch on an arc $(v, w)$ (Section~\ref{sec:arc-branching}) and add the two resulting subproblems to $\mathcal{Q}$\label{algline:cbb-branch}
        }

        \lIf{$\text{IsFeasible}$}{$\UB = K$}
        \lElse{$\LB = K + 1$}
    }

    \textbf{return} incumbent solution

  \caption{\label{alg::cbb}CB\&B Algorithm.}
\end{algorithm}

\subsection{Dual Feasible Functions}\label{sec:dual-feasible-function-bounds}
Several dual feasible functions (DFFs) have been proposed for the CSP, as surveyed by~\citet{Clautiaux_2010}. A function \(f:[0,L]\to[0,\widehat L]\) is \emph{dual feasible} if, for every pattern \(P\), \(\sum_{i\in P} s_i \le L\) implies \(\sum_{i\in P} f(s_i) \le \widehat L\). Thus, \(\left\lceil \sum_{i\in I} d_i f(s_i)/\widehat L \right\rceil\) is a valid lower bound for the CSP. A DFF is maximal if it is not dominated by another DFF. Although~\citet{Clautiaux_2010} discuss several maximal functions and their compositions, our preliminary experiments showed that a small subset is sufficient for our benchmark. Therefore, we use only the functions $f^\lambda_0$, $f^\lambda_{\text{BJ},1}$, $f^\lambda_{\text{CCM},1}$, and $f^\lambda_{\text{VB},2}$ presented below, without applying any composition.

Function \( f^\lambda_0 : [0, L] \rightarrow [0, L]\), with \( \lambda \in \left[0, \frac{L}{2}\right] \), is used implicitly in the lower bound \( L_2 \) proposed by~\citet{Martello_1990}. Function \(f^\lambda_{\text{BJ},1}\) can be computed for integer data by dividing all item lengths by an integer parameter \(\lambda \in \{2,\ldots,L-1\}\) that does not divide \(L\), as shown by~\citet{Clautiaux_2010}. Let \(\phi = \lambda - (L \bmod \lambda)\). These functions are defined as follows:
\[
\begin{aligned}
f^\lambda_0(x) = 
\begin{cases}
L, & \text{if } x > L - \lambda, \\
x, & \text{if } \lambda \leq x \leq L - \lambda, \\
0, & \text{if } x < \lambda,
\end{cases}
\quad
f^\lambda_{\text{BJ},1}(x) =
\begin{cases}
\left\lfloor \frac{x}{\lambda} \right\rfloor \phi,
& \text{if } x \bmod \lambda \leq L \bmod \lambda, \\[2mm]
\left\lfloor \frac{x}{\lambda} \right\rfloor \phi
+ x \bmod \lambda - L \bmod \lambda,
& \text{otherwise.}
\end{cases}
\end{aligned}
\]

Function \( f^\lambda_{\text{CCM},1}: [0, L] \rightarrow \left[0, 2\left\lfloor \frac{L}{\lambda} \right\rfloor\right] \), with \( \lambda \in \{1,\ldots,\lfloor L/2 \rfloor\} \), and function \(f^\lambda_{\text{VB},2}\), with \(\lambda \in \{2,\ldots,L\}\), are defined as follows:
\[
\begin{aligned}
f^\lambda_{\text{CCM},1}(x) = 
\begin{cases}
2\left( \left\lfloor \frac{L}{\lambda} \right\rfloor - \left\lfloor \frac{L - x}{\lambda} \right\rfloor \right), & \text{if } x > \frac{L}{2}, \\
\left\lfloor \frac{L}{\lambda} \right\rfloor, & \text{if } x = \frac{L}{2}, \\
2\left\lfloor \frac{x}{\lambda} \right\rfloor, & \text{if } x < \frac{L}{2},
\end{cases}
\hspace{1cm}
f^\lambda_{\text{VB},2}(x) =
\begin{cases}
2\lambda-2, & \text{if } L-\frac{L}{\lambda} < x \leq L, \\
2\left\lfloor \frac{\lambda x}{L} \right\rfloor, & \text{if } \frac{L}{2} < x \leq L-\frac{L}{\lambda}, \\
\lambda-1, & \text{if } x = \frac{L}{2}, \\
2\left\lceil \frac{\lambda x}{L} \right\rceil - 2, & \text{if } \frac{L}{\lambda} \leq x < \frac{L}{2}, \\
0, & \text{if } 0 \leq x < \frac{L}{\lambda}.
\end{cases}
\end{aligned}
\]

The best bound produced by $f^\lambda_0$ can be computed in $\mathcal{O}(n \log n)$ time~\citep{Martello_1990}, whereas for $f^\lambda_{\text{CCM},1}$, $f^\lambda_{\text{VB},2}$, and $f^\lambda_{\text{BJ},1}$, it can be computed in $\mathcal{O}(nL)$ time.

\subsection{Initial Heuristics}\label{sec:initial-upper-bound-heuristics}
For all initial heuristics, we consider the BPP instance \(I_{\text{BPP}}\) derived from \(I\), obtained by creating \(d_i\) BPP items of length \(s_i\) for each CSP item type \(i \in I\).

First, we employ several constructive heuristics, namely First Fit Decreasing (FFD), Best Fit Decreasing (BFD), and a modified Best Two Fit heuristic. The latter depends on a parameter $k$, is run once for each value $k \in \{0,1,2,4,7,10,15\}$, and works as follows. In each execution, we initially ignore all unit-length items. The algorithm then proceeds iteratively. At each iteration, a new bin $B$ is opened and filled by repeatedly selecting the largest available item that fits into the remaining capacity of $B$. When no additional item fits, if the residual capacity of $B$ exceeds \(k\), the algorithm attempts to replace the last inserted item with two still-unassigned items whose total length is as large as possible without violating the capacity constraint. If such a replacement is feasible, the removed item is returned to the set of available items. The resulting bin $B$ is inserted into a partial solution, and a new iteration starts. This process continues until all non-unit-length items have been packed. Finally, the unit-length items are packed greedily into the remaining residual capacity of the existing bins, creating new bins only if necessary. The motivation for this variant is that using all small items to completely fill the first bins may leave too few small items for the remaining bins, resulting in poorly filled final bins and, consequently, a lower-quality solution. Thus, it may be more effective to accept a small residual capacity in some bins.

Our second type of initial heuristic is a reimplementation of the Consistent Neighborhood Search (CNS) metaheuristic proposed by \citet{Buljubasic_2016} for the BPP\@. The method starts from an upper bound \(\UB\), obtained by our previous heuristics, and then attempts to iteratively reduce it. For a target number of bins \(m = \UB - 1\), the algorithm keeps \(m-2\) bins from the incumbent solution, while the remaining items are left temporarily unpacked. The objective of the local search is to minimize the total length of the unpacked items so that they can eventually be partitioned into two bins, yielding an improved solution. The neighborhood consists of moves and swaps between packed and unpacked items; no moves directly between items packed in the bins are performed. Although the original algorithm consists of two phases, namely a tabu search and a descent procedure, we use only the tabu search phase. The descent procedure allows moves involving a larger number of items, but the computational results reported by the authors indicate that this phase only rarely improves the solution.

We repeatedly invoke CNS as long as the difference between LB and UB indicates that an improvement over the incumbent solution is still possible. At each iteration, the CNS is stopped as soon as one of the following conditions is met: an improved solution is found, \(10^4\) moves have been performed, a running time of one second is reached after at least \(10^3\) moves, or no valid move is available in the tabu search.

Finally, we incorporate the polynomial-time algorithm developed for the AI class by~\citet{Silva_2026_AI_ANI}. Although this algorithm is usually very fast, the time spent on it may be unproductive when the instance does not belong to the AI class. Therefore, we execute it using an interruptible scheduling mechanism: the heuristic is invoked every 5 seconds, with a time limit of 0.5 seconds per call, until it terminates. Its first execution occurs after CNS, whenever neither CNS nor the preceding constructive heuristics closes the gap. In subsequent calls, its time budget is checked before the fixing procedures are applied.

\subsection{Preprocessing Rules}\label{sec:preprocessing-rules}
Two preprocessing techniques are used to reduce the size of the instance \( I' \), considering that it must be packed into \( K \) bins. Both rules are applied repeatedly as long as they continue to reduce the instance.

\paragraph{Rule 1: Full bins with two item types.} If there exist two item types \( i, j \in I' \) — possibly with \( i = j \) when \( d_i \geq 2 \) — such that \( s_i + s_j = L \), then we can fix one \(i\)-item and one \(j\)-item to be packed together in the same bin. Suppose this is not the case in some solution with \( K \) bins. Let \( B_i \) be the bin in which an \(i\)-item is packed. Since in a perfect packing solution \( i \) must be packed with other item types of total length \( s_j = L - s_i \), we could swap a \(j\)-item with the item types currently assigned to $B_i$ excluding $i$, resulting in an equivalent solution that still uses \( K \) bins. Thus, if a feasible solution exists, then there is one in which \( i \) and \( j \) are packed together. We can then decrease the demand for $i$ and $j$ by one and then add to $I'$ an item type $k$ with $s_k = L$.

\paragraph{Rule 2: Mandatory waste for a given item type.} Without loss of generality, we assume that the $\varepsilon$-item is the unique item type with unit length. For each item type \(i\in I'\setminus\{\varepsilon\}\), we solve a Subset Sum Problem (SSP) to compute the maximum occupancy \(L_i\) of a bin containing at least one copy of \(i\) and no copy of \(\varepsilon\). If $L_i < L$, then $L - L_i$ dummy \(\varepsilon\)-items must be packed with one \(i\)-item. If $d_{\varepsilon} < L-L_i$, then $I'$ cannot be packed into $K$ bins. Otherwise, we can replace one copy of $i$ and $L - L_i$ copies of $\varepsilon$ by one copy of the item type with length $s_i + L - L_i$. The SSPs are solved using the state-of-the-art knapsack solver named RECORD~\citep{Silva_2026_record}.

\subsection{Satisfiability Arc-flow Formulation}\label{sec:satisfiability-arc-flow-formulation}
The AFF is a pseudopolynomial model based on a graph in which each vertex represents a partial bin filling and each arc represents the packing of an item type at a given position. We next introduce a satisfiability version of the AFF, hereafter called SAT-AFF\@, which decides whether \(I'\) admits a perfect packing into \(K\) bins. Since SAT-AFF is handled within the CB\&B procedure in Algorithm~\ref{alg::cbb} (lines~\ref{algline:cbb-create-sataff}--\ref{algline:cbb-branch}), we present the model for a generic CB\&B node \(N\). Let \( \Spart \) be the set of bins already fixed at \(N\), including any item types of length \( L \) introduced by preprocessing. Let \( \Ibar \subseteq I' \) be the set of item types not yet packed in \( \Spart \), and let \( \dbar_i \) be the remaining demand of item type \( i \in \Ibar \). Also, let \( K_r = K - |\Spart| \) be the number of remaining bins. Thus, at node \(N\), it remains to decide whether \( \Ibar \) can be packed using exactly \( K_r \) bins.

In SAT-AFF, we define a flow network with vertex set $\mathcal{V} = \{0, 1, \dots, L\}$ and arc set $\mathcal{A}$, where $s = 0$ is the source and $t = L$ is the sink. For each $i \in \Ibar$, we define a set of inclusion arcs $\mathcal{A}_i \subset \mathcal{A}$ containing arcs $(u, v)$ for each $0 \leq u, v \leq L$ such that $v - u = s_i$. Since the residual instance must be packed perfectly, the network contains no loss arcs, unlike the traditional AFF\@. The SAT-AFF model is then given by
\begin{align} (\text{SAT-AFF})\quad &\sum_{(v, w) \in \mathcal{A}} \varphi_{vw} - \sum_{(w, x) \in \mathcal{A}} \varphi_{wx} = \begin{cases} -K_r & \text{if $w = s$},\\ K_r & \text{if $w = t$},\\ 0 & \text{otherwise}, \end{cases} && \forall w \in \mathcal{V}, \label{aff::conser}\\ &\sum_{(v, w) \in \mathcal{A}_i} \varphi_{vw} = \dbar_i, && \forall i \in \Ibar, \label{aff::cover}\\ &\ell_{vw} \leq \varphi_{vw} \leq u_{vw}, && \forall (v, w) \in \mathcal{A}, \label{aff::bounds}\\ &\varphi_{vw} \in \mathbb{Z}_+, && \forall (v, w) \in \mathcal{A}. \label{aff::end} \end{align}
The variables $\varphi_{vw}$ represent the flow along each arc $(v, w)$. Constraints~\eqref{aff::conser} impose flow conservation, while constraints~\eqref{aff::cover} ensure that each item type~$i$ is covered exactly $\dbar_i$ times. Constraints~\eqref{aff::bounds} define lower and upper bounds on the flow variables. These bounds are initially set to $\ell_{vw} = 0$ and $u_{vw} = \dbar_i$ for each arc $(v, w) \in \mathcal{A}_i$. Then, during the execution of the SAT-AFF solution algorithm, they are tightened by arc-bound tightening procedures and by the branching scheme.

Observe that each $s$-$t$ path in the network corresponds to a pattern $P$, that is, a multiset of item types that can be packed into a bin. Since the item types along an $s$-$t$ path do not necessarily follow a specific order, a single pattern~$P$ may be represented by multiple paths, leading to a large symmetry. We use the Waste-limited Network (WLN) by~\citet{Loti_2023}, which reduces these symmetries and is described in Appendix~\ref{sec:sat-aff-network-construction}.

In what follows, an ordered path is a path in which the item types appear in non-increasing order of size. The WLN ensures that every CSP solution can be represented in the resulting network using ordered $s$-$t$ paths, and several of our algorithmic components rely on this ordered-path representation.

\subsection{Circulation Relaxation of SAT-AFF}\label{sec:circulation-relaxation-of-sat-aff}
We define the Circulation Relaxation~(CR) as the relaxation of SAT-AFF obtained by removing the demand constraints~\eqref{aff::cover} from all item types. In this relaxation, the goal is to find a circulation \( \vcr \) that satisfies the arc capacity bounds \( \ell_{vw} \leq \vcr_{vw} \leq u_{vw} \) for every arc \( (v, w) \in \mathcal{A} \), while ensuring that the flow satisfies the vertex demands imposed by~\eqref{aff::conser}, to \( b_s = -K_r \), \( b_t = K_r \), and \( b_v = 0 \) for all other \( v \in \mathcal{V} \setminus \{s, t\} \). This problem can be solved through a reduction to a maximum flow problem (see Appendix~\ref{sec:max-flow-reduction-for-the-circulation-relaxation} for details). The resulting maximum flow instance is solved using the highest-label push-relabel algorithm with gap relabeling heuristic by~\citet{Cherkassky_97}.

The CR is particularly useful when many arcs already have strictly positive lower bounds. It can also help reveal bottlenecks in the network: in some cases, it may be impossible to satisfy all lower bounds without exceeding some upper bounds or deviating from the total flow \( K_r \).

\subsection{Lagrangian Relaxation of SAT-AFF}\label{sec:lagrangian-relaxation-of-sat-aff}
We now introduce a Lagrangian Relaxation (LR) of the SAT-AFF model to detect infeasibility. Two straightforward variants arise: LR-F, which dualizes the flow-conservation constraints~\eqref{aff::conser}, and LR-D, which dualizes the demand constraints~\eqref{aff::cover}. When solved to optimality, both LR-F and LR-D are as strong as the LP relaxation of SAT-AFF\@. Since we do not rely on mathematical programming solvers, we solve these LRs using several variants of the Subgradient Method (SGM). Under standard assumptions, SGMs achieve at best a sublinear convergence rate of $O(1/\sqrt{h})$, where $h$ is the number of iterations (see, e.g., Section~3.1 of \citealp{Bubeck_2015}). This rate implies that a tenfold reduction in the error may require a hundredfold increase in the number of iterations, which makes genuine convergence behavior difficult to observe in practice. For the CSP, we tested several SGMs on both LR-F and LR-D and observed that SGMs behave more like a heuristic that samples solutions from the solution space than like a procedure that truly converges to an optimal solution.

These findings are not surprising, since SGMs are known to exhibit slow and unstable convergence (see Section 9.1 of~\citealp{Guignard_2003}). Moreover, they are rarely used as the main bounding technique in state-of-the-art methods for classical combinatorial optimization problems whose efficiency depends on strong bounds, with only a few notable exceptions~(e.g., \citealp{Tanaka_2009}). Nonetheless, despite this behavior, the LR solved by SGM can still occasionally provide good bounds, or even converge well when the network has been sufficiently reduced by fixing techniques, since in such cases the subgradients may behave similarly to gradients. In the absence of stronger alternatives, LR serves as our feasibility check technique.

In preliminary experiments, we compared both LR variants under the same time budget and found that LR-D consistently outperformed LR-F\@. This result is particularly interesting because LR-D has a substantially harder subproblem, which reduces the number of SGM iterations by orders of magnitude compared with LR-F\@. Motivated by these results, we adopted LR-D in our CB\&B.

To derive LR-D, hereafter simply referred to as LR, we treat SAT-AFF for the residual instance $\Ibar$ as a minimization problem with a zero objective function. By dualizing the demand constraints~\eqref{aff::cover}, we associate a Lagrangian multiplier $\beta_i$ with each $i \in \Ibar$, resulting in the following objective function:
\[
z_{\mathrm{LR}}(\beta) = \min \left\{ \sum_{i \in \Ibar} \beta_i \left( \dbar_i - \sum_{(v, w) \in \mathcal{A}_i} \varphi_{vw} \right) \right\}.
\]

For any fixed $\vbeta \in \mathbb{R}^{|\Ibar|}$, $z_{\mathrm{LR}}(\vbeta)$ provides a valid lower bound on the optimal value of SAT-AFF\@, and the Lagrangian dual consists of finding $\beta \in \mathbb{R}^{|\Ibar|}$ that maximizes $z_{\mathrm{LR}}(\beta)$. If there exists $\vbeta$ such that $z_{\mathrm{LR}}(\vbeta)>0$, then SAT-AFF is infeasible. Indeed, arbitrarily large values of $z_{\mathrm{LR}}(\beta)$ can be obtained by scaling $\vbeta$, so the Lagrangian dual is unbounded. Since the LR provides a dual lower bound, Farkas' Lemma certifies that the primal SAT-AFF is infeasible. Conversely, if $z_{\mathrm{LR}}(\vbeta)\leq 0$ for a fixed $\vbeta$, no conclusion about feasibility can be drawn, since every feasible solution of SAT-AFF has objective value zero for every $\vbeta$. Because $\vbeta$ is fixed in the subproblem, the objective function can be written as
\[
z_{\mathrm{LR}}(\beta) = \sum_{i \in \Ibar} \beta_i \dbar_i + \min \left\{ \sum_{i \in \Ibar} \sum_{(v, w) \in \mathcal{A}_i} -\beta_i \varphi_{vw} \right\}.
\]

The remaining constraints define a flow problem with demands at \(s\) and \(t\) and lower and upper bounds on the arcs. Therefore, for any fixed \(\vbeta \in \mathbb{R}_+^{|\Ibar|}\), the Lagrangian subproblem becomes a \emph{minimum-cost circulation problem}, i.e., it has the same structure as CR but with an additional cost function to minimize. Our LR is solved by the SGM described in Section~\ref{sec:solving-the-lagrangian-relaxation}.

\subsection{Lagrangian-based Primal Heuristics}\label{sec:primal-heuristics-from-lagrangian-solutions}
During the processing of a CB\&B node, we also try to construct feasible solutions from the integer flows produced while solving the LR\@. If an LR solution uses each item type exactly according to its demand, then the current SAT-AFF is solved. Hence, we assume that this is not the case.

The first procedure is a \emph{greedy decomposition heuristic} applied to every LR solution. We greedily decompose \(\vlr\) into \(K_r\) \(s\)-\(t\) paths by repeatedly following arcs with positive flow and decreasing their residual flow by one. The resulting patterns (paths) may overcover some item types and leave others undercovered. Therefore, we iterate over the generated paths and greedily remove those responsible for overcoverage. This yields a partial solution in which some items may still be undercovered. Thus, we complete the residual demands using the modified Best Two Fit procedure described in Section~\ref{sec:initial-upper-bound-heuristics}. If the resulting solution uses exactly the target number of bins, the current SAT-AFF is solved.

The second procedure is a \emph{demand-repair heuristic}. Since it is computationally expensive, we apply it only once per LR call, using an arbitrarily selected LR solution. We again decompose the current flow into $K_r$ paths, which again may overcover some item types while leaving others undercovered. We define the total violation of a set of paths as the sum, over all item types, of the absolute difference between the residual demand and the current coverage. As long as some item types are overcovered, we select a path to remove by prioritizing paths that do not cover undercovered item types, breaking ties by choosing the path whose removal yields the largest reduction in the total violation. After this step, no item type is overcovered, and the heuristic is set to perform at most \(\max\{200, \sum_{i \in \Ibar} \dbar_i\}\) repair iterations, as follows. If there are $K_r$ active paths at the beginning of an iteration, then a solution to SAT-AFF has been found. Otherwise, the iteration searches for an admissible $s$-$t$ path that satisfies the arc upper bounds and does not overcover any item type, ordering candidate arcs so as to favor item types with larger undercoverage. If no admissible completion is found, the heuristic randomly selects an undercovered item type and searches for a path containing it with few conflicts. A conflict corresponds either to exceeding an arc upper bound or to overcovering an item type. The selected path \(Q\) is inserted, and other active paths are then removed, whenever possible, until all overcoverage and arc-capacity violations disappear; \(Q\) itself is never removed. The active patterns define a partial solution, and for each such solution we try to pack the uncovered items using BFD\@. If no solution with \(K_r\) bins is found, we run the CNS metaheuristic with a running time limit of one second and a limit of $10^3$ moves, starting from the BFD solution with the fewest bins. If a solution with \(K_r\) bins is found, the current SAT-AFF is solved.

\subsection{Arc Branching}\label{sec:arc-branching}
We employ a \emph{strong branching scheme} on arcs $(v,w)$ that partitions the search space via the bounds $\ell_{vw}$ and $u_{vw}$ and an average primal solution $\overline{\varphi}^{\mathrm{avg}}$ (see Section~\ref{sec:solving-the-lagrangian-relaxation}). For each $(v,w)\in\mathcal{A}$, we have $\ell_{vw} \le \overline{\varphi}^{\mathrm{avg}}_{vw} \le u_{vw}$. At each CB\&B node, we select up to $k=10$ candidate arcs.

An arc $(v,w)$ is eligible if $\overline{\varphi}^{\mathrm{avg}}_{vw} > \ell_{vw}$. We construct a set $\mathcal{C}$ of at most $k$ eligible arcs according to the following lexicographic criteria: (i) fewer vertices required to reach $v$ from the source; (ii) $\overline{\varphi}^{\mathrm{avg}}_{vw} \notin \mathbb{Z}_+$; (iii) larger fractional distance $\left|\lfloor \overline{\varphi}^{\mathrm{avg}}_{vw} \rceil - \overline{\varphi}^{\mathrm{avg}}_{vw}\right|$, where $\lfloor \overline{\varphi}^{\mathrm{avg}}_{vw} \rceil$ denotes an integer closest to $\overline{\varphi}^{\mathrm{avg}}_{vw}$; (iv) larger item length, given by $w-v$; and (v) smaller tail index $v$.

To motivate the criterion (i), consider, for a vertex $v$, the capacity cut $\sum_{(w,x)\in\mathcal{A}: w \le v < x} u_{wx}$, that is, the total capacity of arcs covering $v$. Vertices closer to the source tend to induce tighter capacity cuts, so branching on arcs crossing such vertices often reveals bottlenecks earlier. However, minimizing only $v$ may favor vertices that can be reached only by using small items. Since branching on larger items is usually more effective, we use the number of vertices required to reach $v$ as a more robust measure of proximity. Criteria (ii)--(iii) favor fractional arcs that are far from integrality, as branching on nearly integral values is typically less effective. Since eligibility only requires $\overline{\varphi}^{\mathrm{avg}}_{vw} > \ell_{vw}$, all selected candidates may still be integer-valued. This is intentional, as \(\overline{\varphi}^{\mathrm{avg}}\) often has very low quality. The remaining criteria act mainly as tie-breakers.

Given $\mathcal{C}$, for each $(v,w)\in\mathcal{C}$ we create two children by imposing $\ell_{vw}=\lceil \overline{\varphi}^{\mathrm{avg}}_{vw}\rceil$ in one child and $u_{vw}=\lceil \overline{\varphi}^{\mathrm{avg}}_{vw}\rceil-1$ in the other. Each child is processed using the routine in lines~\ref{algline:cbb-processing-start}--\ref{algline:cbb-lr} of Algorithm~\ref{alg::cbb}. The Lagrangian relaxation and the procedures derived from its solution are skipped during this evaluation due to their computational cost. This light evaluation may already detect infeasibility: if both children are infeasible, the current node is pruned; if exactly one is infeasible, the fixing corresponding to the other child is enforced.

Hence, we restrict $\mathcal{C}$ to arcs for which both children remain feasible. If $\mathcal{C}$ becomes empty, we reoptimize the current node relaxation (lines~\ref{algline:cbb-processing-start}--\ref{algline:cbb-lr}) and rebuild $\mathcal{C}$. We then select the branching arc $(v,w)\in\mathcal{C}$ that maximizes, in lexicographic order: (i) $v$ is the source vertex; (ii) the item length associated with $(v,w)$; and (iii) smaller head vertex $w$.

\section{Solving the Lagrangian Relaxation}\label{sec:solving-the-lagrangian-relaxation}
In this section, we describe how we solve the LR of SAT-AFF (introduced in Section~\ref{sec:lagrangian-relaxation-of-sat-aff}) using an SGM. The subproblem to be addressed at each subgradient iteration is a minimum-cost circulation problem (MCCP), which we solve through a  Network Simplex Algorithm (NSA)\@. The NSA incorporates a row generation technique that provides a significant speedup and is described in Appendix~\ref{sec:specialized-network-simplex-algorithm}. In principle, the SGM must rely on floating-point arithmetic, which could compromise numerical safety. We next describe our SGM and explain how we ensure that the algorithm remains numerically exact, a concern also addressed by~\citet{Baldacci_2024} and~\citet{Silva_2025}.

At the root node of the CB\&B tree, we initialize the LR with multipliers $\vbeta_i = s_i$, where $s_i$ denotes the length of item type~$i$. At all other nodes of the tree, the multipliers are initialized using the final values obtained at their parent node. We convert the floating-point multipliers $\vbeta$ into scaled integer multipliers $\tbeta$ by setting $\tbeta_i=\lfloor \thetaint \vbeta_i \rfloor$, where $\thetaint$ is an integer scaling factor defined at the end of this section. These integer multipliers $\tbeta$ are necessary to ensure the numerical correctness of the CB\&B algorithm and are used to solve the MCCP, evaluate the Lagrangian bound, and perform reduced-cost bound tightening (presented in Section~\ref{sec:reduced-cost-bound-tightening}).

Our SGM runs for at most 200 iterations, or until the current CB\&B node is detected to be infeasible. At each iteration \(h\), we solve the MCCP in which each arc \((u,v) \in \mathcal{A}_i\) has cost \(c_{uv} = -\tbeta_i^h\), where \(\tbeta^h\) is the current vector of scaled integer multipliers. Let \(\vlr_h\) denote the solution obtained, and let \(f_i^h\) be the number of times item type \(i\) appears in \(\vlr_h\). The subgradient \(g^h\) is computed componentwise as \(g_i^h = \dbar_i - f_i^h\).

The average primal solution \(\overline{\varphi}^{\mathrm{avg}}\) used for arc branching is the arithmetic mean of the LR solutions obtained during the SGM run.

Although we initially considered using the Polyak step size~\citep{Polyak_1987} to update the multipliers, we observed significant instability: the algorithm would sometimes diverge, producing increasingly worse lower bounds. To address these issues, we adopted the stabilized filtered direction of Camerini--Fratta--Maffioli (CFM)~\citep{Camerini_1975}, combining a filtered direction based on the heavy ball method with a clipped Polyak step. In the CFM method, rather than using the raw subgradient $g^h$ directly, we compute a search direction $\Delta^h$ via the recurrence $\Delta^{h} = g^{h} + \alpha^h \Delta^{(h-1)},$ where the filter coefficient $\alpha^h$ is given by
\[
\alpha^h =
\min\left\{0.9,\,
\max\left\{0,\,
-\gamma^h_1
\frac{\sum_i g^h_i \Delta^{(h-1)}_i}
{\sum_i (\Delta^{(h-1)}_i)^2}
\right\}
\right\}.
\]
This direction is intended to reduce zigzagging. We use $\gamma_1^h = 1.4$ in the computational experiments. Clipping $\alpha^h$ at $0.9$ prevents the previous direction $\Delta^{(h-1)}$ from dominating the update, which is important because we have observed that excessive influence from $\Delta^{(h-1)}$ can lead to cycling in the LR solutions $\vlr_h$. We initialize the previous direction at zero and set $\alpha^h=0$ whenever its denominator is zero. If filtering yields $\Delta^h=0$ with $g^h\ne0$, we restart with $\Delta^h=g^h$.

The penalty $\rho^h$ of current solution $\vlr_h$ and the step size $\theta^h$ are defined as:
\[
\begin{aligned}
\rho^h &= \sum_i g_i^h \cdot \tbeta_i^h / \thetaint = z_{\mathrm{LR}}(\tbeta^h / \thetaint)
\quad
\text{~and~}
\quad
\theta^h = \min\left\{\gamma^h_2,\ \frac{\gamma^h_2 - \rho^h}{\sum_i \left(\Delta^{h}_i\right)^2}\right\}
\end{aligned}
\]
where \(\gamma_2^h = \frac{1}{h+1}\). Note that if there exists a solution with \(K_r\) bins for the current CB\&B node, then the maximum penalty induced by any multiplier is zero, and this penalty is attained by \(\vbeta_i = s_i\) for all \(i \in \Ibar\). Therefore, if we find $\vbeta$ such that \(\rho^h > 0\), the current CB\&B node is infeasible.

Furthermore, we observed that with the original Polyak step (without clipping by $\gamma_2^h$), $\rho^h$ can sometimes be negative with a large absolute value $|\rho^h|$, which leads to an excessively large step. This may yield updated multipliers $\vbeta^{h+1}$ that are much worse than $\vbeta^h$, and this deterioration may propagate in subsequent iterations. To prevent such severe divergence, we limit the step size $\theta^h$ to a maximum of $\gamma_2^h$.

We update the floating-point multipliers as:
\[
\vbeta_i^{(h+1)} = \max\{0,\,\vbeta_i^{h} + \theta^h \cdot \Delta_i^{h}\}.
\]

Observe that the numerical correctness of our algorithm is ensured as long as the integer arithmetic operations do not overflow. This holds because any multiplier vector $\vbeta$ yields a valid lower bound for $z_{\mathrm{LR}}(\vbeta)$, including its scaled integer version $\tbeta$. Thus, as long as an optimal solution to the MCCP is obtained for $\tbeta$, the resulting value of $z_{\mathrm{LR}}(\tbeta)$ constitutes a numerically safe lower bound.

We represent a dual solution to the MCCP by vertex potentials $\vpi=(\vpi_v)_{v\in\mathcal{V}}$, associated with the flow-conservation constraints. Let $X(\tbeta)$ denote the maximum absolute cost of an $s$-$t$ path in the LR subproblem for the multipliers $\tbeta$. The vertex potentials satisfy $|\vpi_v|\le K_rX(\tbeta)$, as shown in Appendix~\ref{sec:specialized-network-simplex-algorithm}. Therefore, since the MCCP computations use only additions, we ensure their numerical safety by initially setting $\thetaint$ as the largest power of two not exceeding $2^{59}/(K_rL)$. This choice is sufficient for the initial multipliers $\vbeta$ because $K_rX(\tbeta)=\thetaint K_rL\le2^{59}$. Thus, we obtain a factor-four safety margin for performing the MCCP computations with signed 64-bit arithmetic. If the scaled multipliers become too large in later iterations, which rarely occurs, both $\tbeta$ and $\thetaint$ are replaced by $\lfloor \tbeta / 4 \rfloor$ and $\lfloor \thetaint / 4 \rfloor$. Finally, the arithmetic operations used in the SGM and in the evaluation of $z_{\mathrm{LR}}(\tbeta)$ are performed with 128-bit integers, eliminating numerical issues in these components as well. Although this arithmetic is slower, the number of operations performed in these components is much smaller than in the MCCP\@. Overall, this multiplier-scaling procedure ensures that the algorithm is numerically safe.

\section{Network Reduction and Bound Tightening}\label{sec:network-reduction-and-bound-tightening}
This section presents the reduction and bound-tightening routines applied during the CB\&B search, namely: basic network fixing rules, mandatory-item path fixing, pair-item and single-item completion, DFF fixing, bound propagation, CR bound tightening, and reduced-cost bound tightening. These techniques reduce the network size, and one reduction may enable further reductions. Therefore, they are applied repeatedly, as described in Algorithm~\ref{alg::cbb}.

\subsection{Basic Fixing Rules}\label{sec:basic-network-fixing-rules}
For each item type \(i\), we first check whether the total capacity of its arcs is sufficient to satisfy the remaining demand. If \(\sum_{(v,w)\in\mathcal{A}_i} u_{vw} < \dbar_i\), the node is infeasible. Otherwise, the lower bound of each arc \((v,w)\in\mathcal{A}_i\) can be strengthened as
\[
\ell_{vw}=\max\left\{\ell_{vw},\, \dbar_i-\sum_{(v',w')\in\mathcal{A}_i\setminus\{(v,w)\}}u_{v'w'}\right\}.
\]

Next, we remove vertices and arcs that no longer belong to any \(s\)-\(t\) path. This is done by a depth-first search from \(s\), marking all vertices and arcs that can reach \(t\), and deleting the unmarked ones. If an unmarked arc \((v,w)\) has \(\ell_{vw}>0\), the node is infeasible.

Finally, the fixing techniques may produce ordered \(s\)-\(t\) paths consisting entirely of arcs with positive lower bounds. Such paths are extracted from the network and added to the partial solution \(\Spart\).

\subsection{Mandatory-item Path Fixing}\label{sec:mandatory-item-path-fixing}
After applying the basic fixing rules, we proceed with mandatory-item path fixing. For each arc \((v,w)\in\mathcal{A}\), we identify the item types that must appear in every ordered path containing \((v,w)\), hereafter referred to as mandatory item types, and use them to tighten the upper bound on the arc.

For each \(i \in \{1,\ldots,n+1\}\), let \(M_i(v)\) denote the set of mandatory item types \(i' \ge i\) required to reach the sink \(t\) from vertex \(v\). Let \(\mathcal{U} = \{1, \ldots, n + 1\}\) be an extended universal set. We initialize \(M_{n+1}(v)=\mathcal{U}\) for all \(v \in \mathcal{V} \setminus \{t\}\) and \(M_{n + 1}(t) = \emptyset\). Then, for $i=n,\ldots,1$, we initialize $M_i(v)=M_{i+1}(v)$ for every $v\in\mathcal V$. We perform up to $\dbar_i$ passes over the arcs in $\mathcal A_i$, in increasing order of their tail vertex, applying
\[
M_i(v)\gets
M_i(v)\cap\left(M_i(w)\cup\{i\}\right),
\qquad (v,w)\in\mathcal A_i.
\]
Each pass allows one additional occurrence of item type $i$. Observe that, given \(i \in \Ibar\) and \(v \in \mathcal{V}\), if \(M_i(v)=\mathcal{U}\), then \(t\) cannot be reached from \(v\) using an ordered path with item types \(\{i,\ldots,n\}\).

Thus, for each \(i \in \Ibar\) and each arc \((v,w) \in \mathcal{A}_i\), if \(M_i(w) \notin \{\emptyset,\mathcal U\}\), then every path from \(w\) to \(t\) using only arcs associated with item types \(i' \geq i\) must contain at least one \(j\)-item for each \(j \in M_i(w)\). Hence, any feasible path using \((v,w)\) must also contain at least one \(j\)-item for each such item type \(j\). For \(v \in \mathcal{V}\) and \(i \in \Ibar\), let \(U_i(v)=\min\{\dbar_i,\sum_{(w,x)\in\mathcal{A}_i:\,w\geq v}u_{wx}\}\). Therefore, we tighten the upper bound of \((v,w)\) as follows:
\[
u_{vw}
=
\min\left\{
u_{vw},
\min_{j \in M_i(w)} U_j(w)
\right\}.
\]

Then, similarly, we compute, for each vertex \(v \in \mathcal{V}\) and item type \(i\), the mandatory item types needed to reach the source vertex \(s\) using arcs associated with item types \(i' \leq i\). This information is then used to perform an analogous upper-bound tightening.

\subsection{Single-item and Pair-item Completion}\label{sec:suffix-completion-fixing}
If positive-lower-bound arcs leave \(s\), the current CB\&B node contains partially fixed bins, which we decompose into a set \(\mathcal{R}=\{R_1,\ldots,R_m\}\) of \emph{ordered prefix paths}. Each \(R_k=(v_0,a_1,v_1,\ldots,a_q,v_q)\), with \(v_0=s\) and \(a_j=(v_{j-1},v_j)\), is a sequence of vertices and arcs whose item arcs follow the non-increasing length order. The decomposition is greedy: from an arc \((s,w)\) with \(\ell_{sw}>0\), we repeatedly follow positive-lower-bound arcs, always choosing the longest admissible item type. When no extension is possible, we subtract one unit of flow from the prefix and repeat until no positive flow leaves \(s\).

Our fixing strategy relies on the equivalence classes of solutions introduced by~\citet{Silva_2025}. Given an item \(i\) and a multiset \(S\) such that \(\sum_{j\in S}s_j=s_i\), any solution packing \(i\) and \(S\) in different bins has an equivalent solution obtained by swapping them. We exploit this property to extend partial bins through a procedure based on the solver of~\citet{Silva_2026_AI_ANI} for the ANI class, fixing arcs while preserving at least one solution from each equivalence class. In contrast, all other fixing strategies preserve every feasible solution. Therefore, the techniques do not conflict and can be safely combined.

Let $\widehat{M}_i(v)$ denote the item types that must appear in any ordered path from $v$ using only item types $\{i,i+1,\ldots,n\}$. We set $\widehat{M}_{n+1}(v)=M_{n+1}(v)$ for every $v\in\mathcal V$. For $i=n,\ldots,1$, we initialize $\widehat{M}_i(v)=\widehat{M}_{i+1}(v)$ for every $v\in\mathcal V$ and perform up to $\dbar_i$ passes over the arcs in $\mathcal A_i$, in increasing order of their tail vertex, applying
\[
\widehat{M}_i(v)\gets
\begin{cases}
\{i\},
& \text{if } w=t,\\[2mm]
\widehat{M}_i(v)\cap
\left(\widehat{M}_i(w)\cup\{i\}\right),
& \text{otherwise},
\end{cases}
\qquad (v,w)\in\mathcal A_i.
\]
The only difference between $\widehat{M}_i$ and $M_i$ is the first case, where an item $i$ with arc $(v, t)$ is declared mandatory at $v$. This is valid by the swapping argument for equivalent solutions. Lemma~\ref{lemma::prefix} establishes that $\widehat{M}_i$ can be used for fixing, while Lemmas~\ref{lemma::single} and~\ref{lemma::pair} employ Lemma~\ref{lemma::prefix} to perform arc fixings.

\begin{lemma}~\label{lemma::prefix}
    Consider a prefix \(R_k\) ending at vertex \(v\) after item type \(i\). Any \(j\in\widehat{M}_i(v)\) can be used to extend \(R_k\) without loss of optimality, since either \(j\) appears in every completion of \(R_k\), or every completion contains a subset of items whose total length is \(s_j\) and can therefore be swapped with \(j\).
\end{lemma}

\begin{lemma}[Single-item completion]\label{lemma::single}
    For $j\in\widehat{M}_i(v)$, if $s_j \leq L-v\le 2s_j$ and $(v,v+s_j)$ exists, we can set $\ell_{v,v+s_j}= \max\{\ell_{v,v+s_j}, 1\}$, since all subsequent items (if any) have size at most $s_j$. 
\end{lemma}

\begin{lemma}[Pair-item completion]\label{lemma::pair}
    For $j\in\widehat{M}_i(v)$, if $L-v>2s_j$, the arc $(t-s_j,t)$ exists, and there is an item type $q\ge i$ with arc $(v,t-s_j)$, then we set $\ell_{v,t-s_j}= \max\{\ell_{v,t-s_j}, 1\}$ and $\ell_{t-s_j,t}=\max\{\ell_{t-s_j,t}, 1\}$. This places item $j$ as the last item on the path and uses the equivalence-class argument to conclude that it is optimal to connect $R_k$ and $\{j\}$ using a $q$-item.
\end{lemma}

\subsection{Dual Feasible Function Fixing}\label{sec:dff-path-fixing}
Let $f:[0,L]\to[0,\widehat L]$ be a DFF as defined in Section~\ref{sec:dual-feasible-function-bounds}, with nonnegative integer values $f(s_i)$. For the residual instance $\Ibar$, define $L_f=\sum_{i\in\Ibar}\dbar_i f(s_i)/\widehat L$. Observe that $L_f>K_r$ implies that the current CB\&B node is infeasible.

Assume $L_f \leq K_r$. For $i \in \Ibar$, we use $f(s_i)$ as the value of each arc $(v,w)\in \mathcal{A}_i$. For each arc $(v,w)\in\mathcal{A}_i$ with positive upper bound, let $\gamma_{vw}$ be the maximum value of an $s$-$t$ path containing that arc. These values are computed by two longest-path dynamic programs on the acyclic SAT-AFF network: a forward pass gives the best value from $s$ to each vertex, and a backward pass gives the best value from each vertex to $t$. Thus, $\gamma_{vw}$ is obtained by combining the best prefix, the arc value $f(s_i)$, and the best suffix.

Since $f$ is a DFF, we have $\gamma_{vw}\leq \widehat L$ for every $(v,w)$. Moreover, $\widehat L-\gamma_{vw}$ is the loss incurred by each unit of flow sent through $(v,w)$, and $(\widehat L-\gamma_{vw})/\widehat L$ is the corresponding increase in $L_f$.  Therefore, if the flow on $(v,w)$ is at least $k \in \mathbb{Z}_+$, then $L_f+k(\widehat L-\gamma_{vw})/\widehat L$ is a lower bound on the number of bins. We set $u_{vw}=\min(u_{vw},k)$, where $k \in \{0,\ldots,u_{vw}\}$ is the largest integer such that $L_f+k(\widehat L-\gamma_{vw})/\widehat L \leq K_r$. If $\ell_{vw}>u_{vw}$, the current CB\&B node is infeasible.

The procedure uses the DFFs $f^\lambda_0$, $f^\lambda_{\text{CCM},1}$, and $f^\lambda_{\text{VB},2}$ retained from the initial instance $I'$. These functions are recomputed for $\Ibar$ every ten processed CB\&B nodes, and the two strongest functions from each family are kept for fixing.

\subsection{Bound Propagation}\label{sec:bound-propagation}
In some cases, the bounds of certain arcs can induce tighter bounds on others. To exploit these dependencies, we present linear-time recursions that compute the minimum and maximum amount of flow that can traverse each vertex. Specifically, let $\minin(v)$ and $\maxin(v)$ denote the minimum and maximum flow that can enter vertex $v$, assuming this flow originates at the source $s$. Likewise, let $\minout(v)$ and $\maxout(v)$ represent the minimum and maximum flow that can leave vertex $v$, assuming the flow must reach the sink $t$.

For $s$, we set $\minin(s) = \maxin(s) = K_r$. Thus, for each $v \in \mathcal{V} \setminus \{s\}$ analyzed in ascending order, we define
$$
\begin{aligned}
\minin(v) = \sum_{(w, v) \in \mathcal{A}} \ell_{wv}, \qquad
\maxin(v) = \min\Bigl\{K_r, \sum_{(w, v) \in \mathcal{A}} \min\{u_{wv}, \maxin(w)\}\Bigr\}.
\end{aligned}
$$

For $t$, we set $\minout(t) = \maxout(t) = K_r$. Thus, for each $v \in \mathcal{V} \setminus \{t\}$ analyzed in decreasing order, we define
$$
\begin{aligned}
\minout(v) = \sum_{(v, w) \in \mathcal{A}} \ell_{vw}, \qquad
\maxout(v) = \min\Bigl\{K_r, \sum_{(v, w) \in \mathcal{A}} \min\{u_{vw}, \maxout(w)\}\Bigr\}.
\end{aligned}
$$

Observe that if $\minin(v) > K_r$ or $\minout(v) > K_r$ for some $v \in \mathcal{V}$, the current CB\&B node can be pruned due to infeasibility. When this is not the case, we can attempt to tighten the upper bound $u_{vw}$ of each arc $(v, w) \in \mathcal{A}$ to $\min\{u_{vw}, \maxin(v), \maxout(w)\}$, since the arc cannot carry more flow than what can be supplied by its tail or absorbed by its head.

Furthermore, we can attempt to strengthen the lower bound $\ell_{vw}$ by checking whether the remaining arcs are sufficient to satisfy the minimum flow requirements at the endpoints of $(v, w)$. In particular, if the other incoming arcs of $w$ cannot provide $\minout(w)$ units of flow, or if the other outgoing arcs of $v$ cannot carry $\minin(v)$ units of flow, then arc $(v, w)$ must carry the missing amount. This yields the following two valid inequalities:
$$
\begin{aligned}
\ell_{vw} \geq \minout(w) - \sum_{(x, w) \in \mathcal{A} \setminus \{(v, w)\}} u_{xw}, \qquad
\ell_{vw} \geq \minin(v) - \sum_{(v, x) \in \mathcal{A} \setminus \{(v, w)\}} u_{vx}.
\end{aligned}
$$
Thus, if either inequality is violated, we can increase $\ell_{vw}$ to the corresponding right-hand side.

\subsection{Circulation-relaxation Bound Tightening}\label{sec:circulation-relaxation-bound-tightening}
Now, we show how a feasible solution \( \vcr \) for the CR can be used for bound tightening. Note that \( \vcr \) is likely just one among multiple feasible solutions to the CR\@. A natural question is whether, for a given arc \( (v, w) \), there exists another solution \( \overline{\overline{\varphi}}^{\mathrm{CR}} \) such that \( \vcr_{vw} \neq \overline{\overline{\varphi}}^{\mathrm{CR}}_{vw} \).

\begin{proposition}\label{prop:cr-unit-decrease}
Let \( \vcr \) be a feasible integral solution to the CR and \( (v,w)\in\mathcal{A} \). There exists a solution \( \overline{\overline{\varphi}}^{\mathrm{CR}} \) such that \( \overline{\overline{\varphi}}^{\mathrm{CR}}_{vw} < \vcr_{vw} \) if and only if there exists another solution \( \widehat{\varphi}^{\mathrm{CR}} \) with \( \widehat{\varphi}^{\mathrm{CR}}_{vw} = \vcr_{vw} - 1 \). Moreover, \( \widehat{\varphi}^{\mathrm{CR}} \) exists if and only if there is a directed cycle \( C \) in the residual network containing the reverse arc \( (w,v) \) that (i) has non-zero residual capacity and (ii) contains at least three arcs—that is, excluding the degenerate cycle \( \{(w, v), (v, w)\} \), which does not change the flow over \( (v, w) \).
\end{proposition}

See Appendix~\ref{sec:proof-cr-unit-decrease} for the proof. Therefore, if no such cycle \( C \) exists, we can conclude that the flow on arc \( (v, w) \) cannot be decreased, and we may safely fix its lower bound as \( \ell_{vw} = \vcr_{vw} \). An analogous argument applies for tightening the upper bound \( u_{vw} \). In this case, we must check whether there is a nondegenerate directed cycle in the residual network that contains arc \( (v, w) \), which would allow an increase in the flow through this arc.

Appendix~\ref{sec:fast-cr-based-bound-tightening} presents an efficient procedure for this task that avoids a linear search over the graph for all arcs. Moreover, although this strategy can tighten bounds beyond those obtained by bound propagation, neither method dominates the other. Full dominance could be achieved by computing the minimum and maximum flow attainable on each arc over all CR solutions, but such approaches were not computationally effective in our experiments.

\subsection{Lagrangian-based Reduced-cost Bound Tightening}\label{sec:reduced-cost-bound-tightening}
Reduced costs are commonly used to tighten variable bounds in Lagrangian and LP relaxations. Since our LR subproblem can be interpreted as a particular LP, we next perform reduced-cost bound tightening using the same arguments as those applied to the LP relaxation of a MILP with bounded variables (see, e.g., Section~2 of \citealp{Schurmann_2023}).

Let \( \vlr \) be an optimal solution of the LR subproblem at a given SGM iteration, with objective value \(z(\vlr)\), and let \( \vpi \) be a corresponding dual solution (i.e., vertex potentials). The approach consists of tightening the bounds of an arc \( (v, w) \) using its reduced cost \( \cvw = c_{vw} + \vpi_v - \vpi_w \). If \( \cvw > 0 \), then the arc \( (v, w) \) has flow \( \vlr_{vw} = \ell_{vw} \). In this case, we compute the greatest \( k \in \mathbb{Z}_+ \) such that $z(\vlr) + k \cdot \cvw \leq 0$, and update the upper bound as \( u_{vw} = \min\{u_{vw}, \ell_{vw} + k\} \). On the other hand, if \( \cvw < 0 \), then the arc \( (v, w) \) has flow \( \vlr_{vw} = u_{vw} \). In this case, we compute the greatest \( k \in \mathbb{Z}_+ \) such that $z(\vlr) - k \cdot \cvw \leq 0$, and update the lower bound as \( \ell_{vw} = \max\{\ell_{vw}, u_{vw} - k\} \).

Note that for the same primal solution \( \vlr \) there may exist multiple network simplex bases due to degeneracy, which in turn lead to multiple dual solutions \( \vpi \) satisfying the complementary slackness conditions with \( \vlr \). Some of these dual solutions may be more effective for bound tightening than others. Appendix~\ref{sec:basis-selection-for-reduced-cost-bound-tightening} discusses how to obtain more effective vertex potentials for the current \( \vlr \) solution.

Finally, it is worth noting that although reduced-cost-based fixing can tighten arcs that the CR-based approach cannot, there is no dominance relationship between them. To see this, consider an arc \((v,w)\) with \(\ell_{vw}<\vlr_{vw}<u_{vw}\). Complementary slackness forces its reduced cost to be zero for every corresponding optimal dual solution, which prevents it from being fixed using reduced cost. On the other hand, such arcs may still be fixed by CR-based bound tightening when the residual-cycle test in Section~\ref{sec:circulation-relaxation-bound-tightening} rules out changes to their flow in one or both directions.

\section{Computational Results}\label{sec:computational-results}
We evaluate our CB\&B solver against the most relevant exact algorithms for the BPP and CSP\@. Our solver was implemented in C++ and compiled with GCC 15.2.0. The implementation has been made publicly available at \url{https://gitlab.com/OWNER/REPOSITORY}. All our experiments were performed under a one-hour time limit on a machine equipped with two AMD EPYC 7413 processors at 2.65 GHz and 256 GiB of RAM, running Ubuntu 26.04 LTS\@. Each solver run used a single thread, with up to 40 runs executed concurrently. Each processor has a single-thread PassMark indicator (STPI) of 2400. Since the compared algorithms are sequential but were not all evaluated on the same hardware, we report STPI values only as an approximate indication of single-thread processor performance (the higher the STPI value, the faster the computer). The running times of the algorithms from the literature are not hardware-normalized, but they are directly taken from the original papers. Feature-ablation results for our algorithm are presented in Appendix~\ref{sec:sensitivity-analysis}.

The benchmark classes are taken from the BPPLib benchmark library~\citep{Delorme_2018}: AI, ANI, Falkenauer, Hard, Random, Scholl, Schwerin, and Waescher. We also include in our computational evaluation the recent and challenging SSTriplets classes by~\citet{Silva_2025}. The classes AI, ANI, and SSTriplets are subdivided according to the number of items (which is the number following the class name) and represent the most difficult benchmark sets. They have all been constructed by using properties related to the MIRUP conjecture. A recent preprint~\citep{OpenAI2026BinPacking} claims to disprove such a conjecture by constructing instances with unbounded additive gaps. However, the proposed construction involves an enormous number of items (about $10^{20}$ or more) and hence leads to instances that cannot be used as computational benchmarks. 

We compare against four reference algorithms. BISON~\citep{Scholl_1997} is the classical CB\&B baseline and was run on our machine. The columns \emph{Arc Flow} and \emph{NF-F} report, respectively, the arc-flow formulation using the WLN and the network-flow formulation of~\citet{Loti_2023}; both were evaluated on an Intel Xeon E3-1245 v5 processor with STPI 2230. The column \emph{SSBCP} reports the branch-cut-and-price algorithm of~\citet{Silva_2025}, evaluated on an Intel Xeon E5-2630 v4 processor at 2.20 GHz with STPI 1750.

Recently, \citet{Silva_2026_AI_ANI} proposed specialized algorithms that solve all 500 AI and ANI instances within short running times. As discussed in Sections~\ref{sec:initial-upper-bound-heuristics} and~\ref{sec:suffix-completion-fixing}, we incorporated some of their techniques into our CB\&B algorithm. Additionally, since these specialized algorithms are not general BPP and CSP solvers, we omit their results from the following comparison.

Table~\ref{tab::computational_results} reports, for each class and solver, the number of instances solved to proven optimality (\emph{opt}) and the average running time in seconds over all instances in the class. A dash indicates that no result is available.

\begin{table}[htb]
\small
\centering
\caption{Comparison with exact algorithms on AI/ANI and standard BPP benchmark classes.}
\label{tab::computational_results}
\begin{tabular}{lrrrrrrrrrrr}
\toprule
 &  & \multicolumn{2}{c}{BISON} & \multicolumn{2}{c}{Arc Flow} & \multicolumn{2}{c}{NF-F} & \multicolumn{2}{c}{SSBCP} & \multicolumn{2}{c}{New CB\&B} \\
\cmidrule(lr){3-4}
\cmidrule(lr){5-6}
\cmidrule(lr){7-8}
\cmidrule(lr){9-10}
\cmidrule(lr){11-12}
Class & \# ins & opt & time & opt & time & opt & time & opt & time & opt & time \\
\midrule
AI 202  & 50   & 4 & 3380.1 & \textbf{50} & 21.5   & \textbf{50} & 2.0    & \textbf{50} & 0.4   & \textbf{50} & \textbf{0.1} \\
AI 403  & 50   & 0 & 3600.0 & 44          & 904.2  & \textbf{50} & 25.2   & \textbf{50} & 5.0   & \textbf{50} & \textbf{2.1} \\
AI 601  & 50   & 0 & 3600.0 & 9           & 3326.9 & 49          & 192.4  & \textbf{50} & 57.1  & \textbf{50} & \textbf{1.3} \\
AI 802  & 50   & 0 & 3600.0 & 0           & 3600.0 & 46          & 566.5  & 48          & 223.7 & \textbf{50} & \textbf{2.1} \\
AI 1003 & 50   & 0 & 3600.0 & 0           & 3600.0 & 36          & 1577.1 & 42          & 794.9 & \textbf{50} & \textbf{11.7} \\
\midrule
ANI 201  & 50  & 0 & 3600.0 & \textbf{50} & 16.3   & \textbf{50} & 3.0    & \textbf{50} & \textbf{0.4}   & \textbf{50} & 1.1 \\
ANI 402  & 50  & 0 & 3600.0 & 42          & 1252.5 & \textbf{50} & 24.9   & \textbf{50} & \textbf{2.2}   & \textbf{50} & 4.3 \\
ANI 600  & 50  & 0 & 3600.0 & 6           & 3473.5 & \textbf{50} & 140.7  & \textbf{50} & \textbf{11.8}  & \textbf{50} & 18.6 \\
ANI 801  & 50  & 0 & 3600.0 & 0           & 3600.0 & 49          & 393.2  & \textbf{50} & \textbf{57.0}  & \textbf{50} & 61.4 \\
ANI 1002 & 50  & 0 & 3600.0 & 0           & 3600.0 & 43          & 1302.5 & 47          & 374.0 & \textbf{50} & \textbf{185.1} \\
\midrule
Falkenauer T & 80   & 48   & 1456.6 & \textbf{80}   & 0.8    & \textbf{80}   & 0.3   & \textbf{80}   & 0.1  & \textbf{80}   & \textbf{0.05} \\
Falkenauer U & 80   & 57   & 1092.7 & \textbf{80}   & 0.1    & \textbf{80}   & 0.1   & \textbf{80}   & 0.01 & \textbf{80}   & \textbf{0.008} \\
Hard         & 28   & 0    & 3600.0 & \textbf{28}   & 39.9   & \textbf{28}   & 23.6  & \textbf{28}   & \textbf{6.4}  & \textbf{28}   & 27.4 \\
Random       & 3840 & 2824 & 967.5  & \textbf{3840} & 1.4    & \textbf{3840} & 0.9   & \textbf{3840} & \textbf{0.05} & \textbf{3840}          & 0.5 \\
Scholl       & 1210 & 1163 & 146.7  & \textbf{1210} & 8.2    & \textbf{1210} & 1.4   & \textbf{1210} & \textbf{0.05} & \textbf{1210} & 0.12 \\
Schwerin     & 200  & 163  & 666.0  & \textbf{200}  & 1.3    & \textbf{200}  & 0.2   & \textbf{200}  & \textbf{0.02} & \textbf{200}  & 0.04 \\
Waescher     & 17   & 12   & 1247.0 & \textbf{17}   & 1510.0 & \textbf{17}   & 161.2 & \textbf{17}   & \textbf{0.3}  & \textbf{17}   & 1.4 \\
\midrule
SSTriplets 216 & 50 & 0 & 3600.0 & -- & -- & -- & -- & \textbf{44} & \textbf{1082.4} & 3 & 3467.3 \\
SSTriplets 405 & 50 & 0 & 3600.0 & -- & -- & -- & -- & \textbf{34} & \textbf{2026.2} & 0 & 3600.0 \\
SSTriplets 648 & 50 & 0 & 3600.0 & -- & -- & -- & -- & \textbf{13} & \textbf{3207.3} & 0 & 3600.0 \\
\bottomrule
\end{tabular}%
\end{table}

Our solver proves optimality for all 500 AI and ANI instances. In contrast, BISON solves only four of them, while Arc Flow, NF-F, and SSBCP solve 201, 473, and 487, respectively. Our average running time is below twelve seconds for every AI class. The ANI classes are more demanding, with the average increasing from 1.1 seconds for ANI 201 to 185.1 seconds for ANI 1002. Nevertheless, our solver closes every instance and is faster on average than the other general algorithms for the largest ANI class.

On the classical Falkenauer, Hard, Random, Scholl, Schwerin, and Waescher classes, our solver proves optimality for all 5455 instances. It is particularly fast on both Falkenauer classes and has average running times below one second on Random, Scholl, and Schwerin. Arc Flow, NF-F, and SSBCP also solve all instances in these classes. SSBCP is generally faster, with the largest difference on Hard, where its average is 6.4 seconds compared with 27.4 seconds for our solver.

The SSTriplets results expose the main limitation of the current approach. Our solver proves optimality for only three of the 150 instances, whereas SSBCP solves 91. BISON solves none, and results for Arc Flow and NF-F are unavailable because the instances were published only recently. Thus, although the proposed CB\&B substantially improves on the classical combinatorial baseline and is competitive on AI, ANI, and several classical classes, it does not match the robustness of SSBCP across the complete benchmark. Overall, considering the fact that our CB\&B algorithm is independent of LP and MILP solvers, its performance can be considered very satisfactory.

\section{Conclusions}\label{sec:conclusions}
We introduced a combinatorial branch-and-bound (CB\&B) algorithm for the bin packing problem and cutting stock problem based on a satisfiability arc-flow formulation. The algorithm combines dual feasible functions, preprocessing, a circulation relaxation, a Lagrangian relaxation solved by a specialized network simplex algorithm, and several bound-tightening and arc-fixing routines. A central design choice is to avoid general-purpose linear programming (LP) and mixed-integer linear programming solvers entirely, hence providing a standalone solver while still exploiting flow-based relaxations that capture much of the strength of arc-flow models.

The computational results show a substantial improvement over the classical CB\&B baseline. The current implementation solves all 500 AI and ANI instances~\citep{Delorme_2016}, and all classical benchmark instances, while often achieving short running times. However, it solves only three SSTriplets instances and is generally slower than the branch-cut-and-price solver SSBCP~\citep{Silva_2025} on the classical classes. These results show that a standalone combinatorial solver can be competitive with LP-based methods on several benchmark families, but they also indicate that the bounding mechanism still needs to be strengthened, especially for SSTriplets.

Future work should therefore focus on strengthening the bounding mechanism while preserving the solver's standalone character. Promising directions include stabilization strategies for the subgradient method (SGM), as well as stronger combinatorial bounds and fixing rules tailored to the structure of SSTriplets instances. Another important direction is to detect and exploit useful instance-specific structure beyond the AI and ANI classes. Finally, it would be valuable to investigate how the proposed CB\&B algorithm can be extended to other cutting and packing problems, where its combination of flow-based relaxations and purely combinatorial search may offer an alternative to LP-based algorithms.

\section*{Acknowledgments}
This work was supported by the National Council for Scientific and Technological Development (CNPq) [Grants 312345/2023-2 and 404779/2025-5]; the São Paulo Research Foundation (FAPESP) [Grants 2022/05803-3, 2023/17964-4, 2024/17437-7, and 2026/09538-3]; and the European Union--NextGenerationEU through the PNRR-TNE project \emph{Green \& Pink for Sustainable Education (GPSEducation)} (Project Proposal TNE23-00012, CUP D74G23000280006), under the Italian National Recovery and Resilience Plan (PNRR), Mission 4 \emph{Education and Research}, Component 1.

\bibliographystyle{informs2014}
\bibliography{main}

\clearpage
\appendix
\section*{Appendices}

\section{Satisfiability Arc-flow Formulation Network Construction}\label{sec:sat-aff-network-construction}
The Satisfiability Arc-flow Formulation (SAT-AFF) network is based on the \emph{Waste-limited Network} (WLN) of~\citet{Loti_2023}. To construct it, we first disregard the unit-length dummy item type \(\varepsilon\), which is later represented by waste arcs. The network is built for the residual instance \(\Ibar\setminus\{\varepsilon\}\), whose item types are sorted in non-increasing order of length. Hence, it contains an \(s\)-\(t\) path for every proper pattern in which each item type \(i\) appears at most \(\dbar_i\) times and the items follow this order. As is common in AFF-based networks, this representation may also encode non-proper patterns or paths that do not strictly respect the prescribed ordering.

The WLN is induced by the set \(\mathcal{P}^{\overline L}\) of proper patterns with waste at most \(\overline L\). For each pattern \(P=\{i_1,\ldots,i_k\}\in\mathcal{P}^{\overline L}\), the network includes the corresponding sequence of inclusion arcs and, if the pattern does not fill the bin exactly, a final waste arc to \(t\). In our implementation, we set \(\overline L=\dbar_{\varepsilon}\), so these waste arcs define the set \(\mathcal{A}_{\varepsilon}\) associated with the dummy item type \(\varepsilon\). An arc \((v,w)\in\mathcal{A}_{\varepsilon}\) may satisfy \(w-v>1\), in which case it represents packing \(w-v\) copies of item \(\varepsilon\).

Since arcs associated with item \(\varepsilon\) may represent multiple copies of \(\varepsilon\), some care is needed in the implementation. For example, consider an arc \((v,w)\in\mathcal{A}_{\varepsilon}\) with \(w-v>1\). Such an arc is not eligible for the pair-item and single-item completion procedure described in Section~\ref{sec:suffix-completion-fixing} because the optimality argument applies only to arcs that represent a single item. Nevertheless, the required adaptations are straightforward.

Hereafter, we assume that every vertex in $\mathcal{V}$ and every arc in $\mathcal{A}$ belongs to an $s$--$t$ path. Thus, $|\mathcal{V}| \leq |\mathcal{A}|+1$, and hence $|\mathcal{V}|=O(|\mathcal{A}|)$.

\section{Max-flow Reduction for the Circulation Relaxation}\label{sec:max-flow-reduction-for-the-circulation-relaxation}
To solve the \emph{Circulation Relaxation} (CR), we apply the standard two-step reduction described in Chapter~11 of~\citet{Schrijver_2003}, which transforms the problem into a \emph{maximum flow problem} using the following two steps.

\paragraph{Step 1: Eliminate lower bounds.} For each arc \( (v, w) \in \mathcal{A} \) with lower bound \( \ell_{vw} \) and upper bound \( u_{vw} \), we define a new residual capacity \( u'_{vw} = u_{vw} - \ell_{vw} \), and force a flow of \( \ell_{vw} \) through the arc by adjusting the vertex demands:
\[
b_v \gets b_v + \ell_{vw}, \quad b_w \gets b_w - \ell_{vw}.
\]
This transformation eliminates all lower bounds while preserving feasibility: any feasible flow in the modified network corresponds to a feasible flow in the original one, once the fixed flows \( \ell_{vw} \) are added back.

\paragraph{Step 2: Reduce to standard max-flow.} Eliminate vertex demands by introducing a \emph{super-source} \( s' \) and a \emph{super-sink} \( t' \). Then, for each vertex \( v \in \mathcal{V} \):
\begin{itemize}
    \item If \( b_v < 0 \), add an arc \( (s', v) \) with capacity \( -b_v \).
    \item If \( b_v > 0 \), add an arc \( (v, t') \) with capacity \( b_v \).
\end{itemize}
We then solve a maximum flow from \( s' \) to \( t' \). If all arcs from \( s' \) are saturated, the resulting flow can be extended to a feasible circulation in the original network (by restoring the fixed flows). Otherwise, no feasible circulation exists.

As mentioned in Section~\ref{sec:circulation-relaxation-of-sat-aff}, the maximum-flow instance is solved using the \emph{highest-label push-relabel algorithm with the gap relabeling heuristic}~\citep{Cherkassky_97}. Although this algorithm has a theoretical complexity of \(\mathcal{O}(|\mathcal{V}||\mathcal{A}| + |\mathcal{V}|^2\sqrt{|\mathcal{A}|})\), it often performs significantly better in practice.

\section{Specialized Network Simplex Algorithm}\label{sec:specialized-network-simplex-algorithm}
Several versions of the \emph{Network Simplex Algorithm} (NSA) can be used to solve the \emph{Minimum-cost Circulation Problem} (MCCP\@). We use a variant that starts with a feasible basis solution and iteratively improves it until the optimal conditions are satisfied. Next, we introduce this NSA version, its row-generation approach, and improvements to provide an efficient row generation process.

\subsection{Network Simplex Algorithm}\label{sec:network-simplex-algorithm}
In the MCCP, let $D = (\mathcal{V}, \mathcal{A})$ be a directed graph with sets of vertices and arcs $\mathcal{V}$ and $\mathcal{A}$, respectively. Each vertex $v \in \mathcal{V}$ has a demand $b_v \in \mathbb{Z}$, and each arc $(v, w) \in \mathcal{A}$ has a cost $c_{vw}$, a lower bound $\ell_{vw}$, and an upper bound $u_{vw}$. Observe that we can assume all lower bounds are equal to zero, since the Step~1 reduction in Appendix~\ref{sec:max-flow-reduction-for-the-circulation-relaxation} guarantees that any optimal solution \( \mathcal{S}' \) in the transformed network corresponds to an optimal solution \( \mathcal{S} \) in the original network, with objective value $ z(\mathcal{S}) = z(\mathcal{S}') + \sum_{(v, w) \in \mathcal{A}} c_{vw} \ell_{vw}$. From this point onward, we always consider the graph obtained after applying the Step~1 reduction.

We say, for any feasible circulation solution $\vcr$, that an arc is free if \( 0 < \vcr_{vw} < u_{vw} \); otherwise, it is restricted. A feasible circulation solution is cycle-free if its underlying graph does not contain any cycles composed solely of free arcs. As we show later, any feasible circulation solution can be transformed into a cycle-free solution with the same or lower cost.

Furthermore, the subgraph induced by the free arcs of a cycle-free solution forms a forest. This forest can be extended into a spanning tree \( T \) by adding restricted arcs (possibly none). An arc \( (v, w) \) is referred to as a tree arc if \( (v, w) \in T \). Every non-tree arc is a restricted arc with \( \vcr_{vw} = 0 \) or \( \vcr_{vw} = u_{vw} \), but a tree arc can be either restricted or free.

Given a feasible cycle-free circulation solution $\vcr$, let \( (T, \mathcal{N}^{\ell}, \mathcal{N}^{u}) \) be a triple, where \( T \) is a spanning tree solution for $\vcr$, and \( \mathcal{N}^{\ell} \) and \( \mathcal{N}^{u} \) denote the sets of non-tree arcs with flow at their lower and upper bounds, respectively. We say that $(T, \mathcal{N}^{\ell}, \mathcal{N}^{u})$ is a (feasible) basis solution for the NSA\@. Given a basis solution $(T, \mathcal{N}^{\ell}, \mathcal{N}^{u})$ and vertex potentials $\vpi$, the reduced cost of an arc $(v, w)$ is $\cvw = c_{vw} + \vpi_v - \vpi_w$. Moreover, $(T, \mathcal{N}^{\ell}, \mathcal{N}^{u})$ and $\vpi$ form a pair of optimal primal and dual solutions if
\begin{align}
    \cvw = 0 &\text{~for every } (v, w) \in T \label{nsa:rc_eq} \\
    \cvw \geq 0 &\text{~for every }(v, w) \in \mathcal{N}^{\ell} \label{nsa:rc_geq} \\
    \cvw \leq 0 &\text{~for every }(v, w) \in \mathcal{N}^{u} \label{nsa:rc_leq}
\end{align}
We denote the corresponding optimal circulation given by an optimal basis $(T, \mathcal{N}^{\ell}, \mathcal{N}^{u})$ as $\vlr$.

Finding vertex potentials \(\vpi\) that satisfy \eqref{nsa:rc_eq} is straightforward. For that, we root our spanning tree $T$ at the source $s$ and set \(\vpi_s = 0\). After this, the remaining potentials are uniquely determined and can be computed in \(\mathcal{O}(|\mathcal{V}|)\) time using a simple depth-first search starting from $s$.

Our NSA begins with vertex potentials \(\vpi\) that satisfy \eqref{nsa:rc_eq} and iteratively selects arcs that violate \eqref{nsa:rc_geq} or \eqref{nsa:rc_leq} to be pivoted. An arc pivot consists of selecting an arc \((v, w) \not\in T\) and pushing the maximum possible flow through it without violating any arc bounds. Since an arc violating \eqref{nsa:rc_geq} or \eqref{nsa:rc_leq} induces a negative cycle, the pivoting operation does not increase the objective function. The amount of flow that can be pushed through this induced cycle is limited by some arc \((y, z)\) (which may not be unique). We refer to \((v, w)\) as the \emph{entering arc} and \((y, z)\) as the \emph{outgoing arc}. By adding \((v, w)\) and removing \((y, z)\) from \(T\), the spanning tree structure is maintained. This process of updating the tree and the vertex potentials can be performed in $\mathcal{O}(|\mathcal{V}|)$.

An iteration is called \emph{degenerate} if the capacity of the induced cycle is zero due to \((y, z)\) being a restricted arc and its flow cannot be increased in the direction of the cycle orientation. In this case, the new basic solution has the same cost as the previous one. Conversely, a \emph{nondegenerate} iteration always reduces the solution cost. By employing cyclic-avoiding strategies for selecting the entering and outgoing arcs, it can be proven that the NSA reaches an optimal basic feasible solution in a finite number of steps, though this number may be exponential in the worst case.

Furthermore, to reduce the number of degenerate iterations, we use what is called a \emph{strong basis}. A strong basis is a triple \( (T, \mathcal{N}^{\ell}, \mathcal{N}^{u}) \) such that it is always possible to send a positive flow from any vertex \( v \) to the source $s$, which is the root of \( T \). Additionally, if we start with a strong basis, then it is always possible to perform a pivot that also results in a strong basis.

Finally, our procedure for obtaining a cycle-free solution and a strong basis is the following. We obtain a solution $\vcr$ for the CR, and check whether the free arcs form a forest using the Union-find data structure. If a cycle is detected, we identify the direction of the cycle with the smallest cost and send flow along it until one or more arcs reach their bounds. Afterward, we reset the process and start a new round from scratch checking whether the free arcs induce a forest. Let $F$ denote the initial number of free arcs. Each cycle elimination makes at least one free arc reach a bound and creates no new free arcs, so at most $F+1$ network scans are required. Each scan takes $\mathcal{O}(|\mathcal{A}|\alpha(|\mathcal{V}|))$ time, yielding an overall worst-case complexity of $\mathcal{O}(F|\mathcal{A}|\alpha(|\mathcal{V}|))$, where $\alpha$ is the inverse Ackermann function. However, in our experiments, none or only a few cycles needed to be eliminated. Once a forest has been obtained, constructing a strong basis is straightforward.

The following proposition establishes the bound on vertex potentials used in the numerical safeguards described in Section~\ref{sec:solving-the-lagrangian-relaxation}.

\begin{proposition}\label{prop:potential-bound}
Consider an integral MCCP flow of value $K_r\ge1$ in the acyclic SAT-AFF network, with nonpositive arc costs and every vertex on an $s$-$t$ path. Let $X(\tbeta)$ denote the maximum absolute cost of an $s$-$t$ path in this network for the current scaled multipliers $\tbeta$. For any strong basis rooted at $s$, with $\vpi_s=0$,
\[
|\vpi_v|\le K_rX(\tbeta)
\qquad\text{for every }v\in\mathcal V.
\]
\end{proposition}

\begin{proof}
Restore the original lower bounds and flow $\varphi$, and write $W(\varphi)=-\sum_{(v,w)\in\mathcal A}c_{vw}\varphi_{vw}$. Strong feasibility and integrality allow one unit of flow along the residual tree path from $v\ne s$ to $s$, producing a flow $\varphi'$ with supply $K_r-1$ at $s$, supply one at $v$, and demand $K_r$ at $t$. Both flows decompose into at most $K_r$ directed paths. Each path can be extended to an $s$-$t$ path and thus has weight at most $X(\tbeta)$. Hence, $W(\varphi),W(\varphi')\in[0,K_rX(\tbeta)]$. Zero reduced costs on tree arcs and $\vpi_s=0$ give $\vpi_v=W(\varphi')-W(\varphi)$, proving the bound. The case $v=s$ is immediate.
\end{proof}

\subsection{Row Generation Approach}\label{sec:row-generation-approach}
Regarding the number of vertices and arcs in our network, observe that $|\mathcal{V}|\in\mathcal{O}(L)$ and $|\mathcal{A}|\in\mathcal{O}(nL)$. However, the arcs carrying positive flow in a circulation solution $\vcr$, together with their incident vertices, may form a much smaller subgraph.

This observation suggests that it may be possible to reach an optimal solution without routing flow through a large portion of the network. If that is the case, updating the potentials of such unused vertices is entirely unnecessary. Motivated by this, we develop an NSA with row generation, in a manner analogous to the simplex algorithm for solving large linear programs.

For any vertex subset \(S\subseteq\mathcal{V}\), let \(\mathcal{A}(S)=\{(v,w)\in\mathcal{A}:v,w\in S\}\) and let \(D(S)=(S,\mathcal{A}(S))\) denote the directed subgraph induced by \(S\). We begin with a circulation solution \( \vcr \) and a subset of vertices \( \Vp \subseteq \mathcal{V} \), where \( \Vp \) contains all vertices \( v \) that are the head or tail of at least one arc carrying positive flow. Additionally, \( \Vp \) may include some vertices with zero flow passing through them. Given \( \vcr \) and the subset \( \Vp \), we run the NSA over the induced directed subgraph \( D' = D(\Vp) \), in order to make \( \vcr \) optimal with respect to \( D' \).

Next, following the classical row-generation approach, we must check whether \( \vcr \) is feasible and optimal for the full graph \( D \). Feasibility is immediate, since \( \mathcal{V} \setminus \Vp \) contains only vertices with zero demand \( b_v \), meaning their flow conservation constraints are trivially satisfied. To check optimality, we must compute potentials for the vertices \( \Vpp = \mathcal{V} \setminus \Vp \) and reduced costs for the arcs \( \mathcal{A}'' = \mathcal{A} \setminus \Aind \).

A standard technique for computing vertex potentials in the literature computes shortest paths from a vertex \( v \) in the residual network \( \overline{D} \), provided that \( v \) can reach all other vertices in \( \overline{D} \). However, such a vertex is not always guaranteed to exist. To address this, we assume without loss of generality that the vertex set \( \mathcal{V} \) contains only vertices that lie on a path between at least one pair \( (v, w) \) such that \( b_v < 0 \) and \( b_w > 0 \). Under this assumption, a multisource shortest-path computation starting from the set \( V_{>} = \{ v \in \mathcal{V} : b_v > 0 \} \) is sufficient to reach all vertices in \( \mathcal{V} \) within \( \overline{D} \).

If there is no negative cycle in \( \overline{D} \), then the resulting distance labels obtained at the end of the shortest-path algorithm can be used as vertex potentials. Otherwise, the shortest-path algorithm detects \emph{unbounded distances} and identifies a negative cycle \( C \).  The current distance labels serve as vertex potentials and reveal at least one arc of \( C \) with negative reduced cost. All vertices \( V(C) \) from this cycle are then added to \( \Vp \), and the process repeats by solving MCCP over the subgraph induced by the updated \( \Vp \).

\subsection{Improving Row Generation Performance}\label{sec:improving-row-generation-performance}
Two main factors influence the row generation process: the efficiency of identifying violated rows and the number of violated rows selected in each iteration.

Regarding the first factor, when the shortest path problem is defined over a general network, every known algorithm in the literature has worst-case complexity \(\omega(|\mathcal{A}|)\). However, our network exhibits structural properties that allow linear time complexity to be achieved.

A valid topological ordering \( O \) of the graph \( D \) is given by \( O = \{s, v_1, v_2, \ldots, t\} \), where vertices are sorted in increasing order of their associated capacities. With respect to this ordering, all arcs \( (v, w) \in \mathcal{A} \) are forward arcs, meaning that vertex \( v \) precedes \( w \) in \( O \).

Let \( (\overline{\varphi}', \vpi') \) be an optimal primal-dual pair for the induced subgraph \( D' = (\Vp, \Aind) \), where \( \Vp \) is the current restricted vertex set. Additionally, let \( \overline{D} = (\mathcal{V}, \overline{\mathcal{A}}) \) denote the residual graph of \( \overline{\varphi}' \), extended from \( D' \) to \( D \). A reverse residual arc \( (w, v) \) exists only when the original arc \((v,w)\) carries positive flow. Hence, every reverse residual arc has both endpoints in \(\Vp\) and is backward with respect to \(O\).

Our objective is to show that \( \overline{\varphi}' \) remains optimal for the full graph \( D \) by extending \( \vpi' \) into feasible vertex potentials \( \vpi \) for \( D \). If such an extension is not possible, we expand \( \Vp \) by including vertices involved in negative cycles. Define \( \vpi \) such that \( \vpi_v = \vpi'_v \) for \( v \in \Vp \), and \( \vpi_v = -\infty \) otherwise. Suppose that the potentials in \( \vpi' \) are fixed, and our goal is to correctly compute the potentials for the remaining vertices \( \Vpp = \mathcal{V} \setminus \Vp \).

An important observation is that the reverse residual arcs have both endpoints in \( \Vp \), and therefore cannot alter the potentials of any vertex outside \( \Vp \), as \( \vpi' \) is already optimal for \( D' \). Consequently, for the purpose of computing this potential extension, we only need to consider forward residual arcs with at least one endpoint outside \(\Vp\), which form an acyclic graph (with respect to $O$).

Given this, our extension algorithm processes the vertices in the reverse order defined by \( O \). For each vertex \( v \) with a finite potential, we examine its incoming forward residual arcs \( (w, v) \), and check whether \( \vpi_w < \vpi_v - c_{wv} \). If so, two cases arise. If \( w \notin \Vp \), we update the potential as \( \vpi_w = \vpi_v - c_{wv} \) and record \( v \) as the parent of \( w \). Otherwise, if \( w \in \Vp \), we have found a negative cycle \( C \) of cost \( c_{wv} + \vpi_w - \vpi_v < 0 \), composed of the arc \((w,v)\), the path from \(v\) through its ancestors, and the tree path within \(D'\). In this case, we store the arc \( (w, v) \) as a candidate cycle to be recovered. This cycle may have zero capacity.

This procedure runs in \( \mathcal{O}(|\mathcal{A}|) \). After the algorithm terminates, we recover up to 10 of the most negative cycles and add their vertices to the set \( \Vp \).

\section{Proof of Proposition~\ref{prop:cr-unit-decrease}}\label{sec:proof-cr-unit-decrease}
\begin{repeatproposition}
Let \( \vcr \) be a feasible integral solution to the CR and \( (v,w)\in\mathcal{A} \). There exists a solution \( \overline{\overline{\varphi}}^{\mathrm{CR}} \) such that \( \overline{\overline{\varphi}}^{\mathrm{CR}}_{vw} < \vcr_{vw} \) if and only if there exists another solution \( \widehat{\varphi}^{\mathrm{CR}} \) with \( \widehat{\varphi}^{\mathrm{CR}}_{vw} = \vcr_{vw} - 1 \). Moreover, \( \widehat{\varphi}^{\mathrm{CR}} \) exists if and only if there is a directed cycle \( C \) in the residual network containing the reverse arc \( (w,v) \) that (i) has non-zero residual capacity and (ii) contains at least three arcs—that is, excluding the degenerate cycle \( \{(w, v), (v, w)\} \), which does not change the flow over \( (v, w) \).
\end{repeatproposition}

\begin{proof}
The reverse implication in the first equivalence is immediate. To prove the forward implication, suppose that there exists a solution \( \overline{\overline{\varphi}}^{\mathrm{CR}} \) such that \( \overline{\overline{\varphi}}^{\mathrm{CR}}_{vw}<\vcr_{vw} \). The difference between the two solutions induces an integral circulation in the residual network of \( \vcr \), which can be decomposed into directed cycles~\citep[Section~3.5]{ahuja1993network}. Since this circulation sends positive flow through \( (w,v) \) and none through \( (v,w) \), at least one cycle contains \( (w,v) \) but not \( (v,w) \). All arcs of this cycle have residual capacity of at least one. Thus, sending one unit of flow along it yields a feasible integral solution \( \widehat{\varphi}^{\mathrm{CR}} \) with \( \widehat{\varphi}^{\mathrm{CR}}_{vw}=\vcr_{vw}-1 \).

This argument also shows that the cycle required by the second equivalence exists. Conversely, sending one unit of flow along such a cycle yields the required solution.
\end{proof}

\section{Fast CR-based Bound Tightening}\label{sec:fast-cr-based-bound-tightening}

This appendix describes a faster implementation of the bound-tightening procedure based on the CR\@. Let \( \overline{D} = (\mathcal{V}, \overline{\mathcal{A}}) \) be the residual network associated with the solution \( \vcr \). We seek to identify the arcs \( (v,w) \in \overline{\mathcal{A}} \) that belong to a directed cycle, since only these arcs can have their flow modified through cycle augmentations. Next, we present an approach that avoids, in practice, performing a linear search over the graph for each arc.

A practical relaxation of this condition is to verify whether an arc \( (v, w) \) lies on a directed trail \( W \), possibly including its reverse arc \( (w, v) \). This reduces to identifying arcs that belong to \emph{strongly connected components} (SCCs) in the residual network, a task that can be accomplished in linear time.

For any arc \( (v, w) \) not contained in an SCC, one of its bounds can be safely tightened to the current flow value \( \vcr_{vw} \), depending on the direction in which no cycle exists. In practice, this operation may have no effect when the flow value already coincides with the arc's bound.

Note that although this relaxation allows vertex repetition, revisiting vertices is not inherently problematic. For each arc \( (v, w) \) in the trail \( W \), one can always identify a cycle \( C \subseteq W \) that includes \( (v, w) \). The main concern arises when the only such cycle \( C \) is a degenerate one composed solely of \( (v, w) \) and its reverse arc \( (w, v) \). Arcs exhibiting this behavior are the only potential false negatives introduced by this relaxation.

To detect some false negatives, we can proceed as follows. Let \(\mathcal{V}_1, \ldots, \mathcal{V}_k\) be a decomposition of \(\mathcal{V}\) into SCCs, and let \(\overline{D}'_i = (\mathcal{V}_i, \overline{\mathcal{A}})\) be the undirected subgraph of \(\overline{D}[\mathcal{V}_i]\), where we compress all parallel edges into a single edge (such as the original edge \((v, w) \in \mathcal{A}\) and its reverse). Note that \((v, w) \in \overline{\mathcal{A}}\) can belong to a cycle in \(\overline{D}\) only if \((v, w)\) is not a bridge in \(\overline{D}'_i\). This is true because if \((v, w)\) is a bridge, removing \((v, w)\) creates two partitions \(\mathcal{V}^1_i\) and \(\mathcal{V}^2_i\), with \(v \in \mathcal{V}^1_i\) and \(w \in \mathcal{V}^2_i\), and every trail containing a vertex \(x \in \mathcal{V}^1_i\) and \(y \in \mathcal{V}^2_i\) must contain both \((v, w)\) and \((w, v)\). Therefore, the only directed cycle containing \((v, w)\) is the degenerate cycle \(\{(v, w), (w, v)\}\). This bridge-finding process can be done in linear time.

All arcs that belong to SCCs but serve as bridges in some \(\overline{D}'_i\) are false negatives, and their bounds may also be tightened. Moreover, an arc \((v, w)\) can only be a false negative if its reverse arc exists; otherwise, if \((v, w) \in W\) for some trail $W$, then there exists a nondegenerate directed cycle \(C \subseteq W\) such that \((v, w) \in C\). Note that an arc \((v, w)\) and its reverse arc exist at the same time if and only if \(\ell_{vw} < \vcr_{vw} < u_{vw}\).

We observe that the number of remaining potential false negatives after applying the previous filter is usually small. Given this and our goal of tightening the bounds of as many arcs as possible, we decide to verify whether each remaining potential false negative \((v, w)\) truly belongs to a cycle. To do this, we perform a linear search in the induced subgraph \(D(\mathcal{V}_i)\), where \(\mathcal{V}_i\) is the SCC containing both \(v\) and \(w\). This search checks for the existence of a directed cycle containing \((v, w)\) without its reverse arc \((w, v)\), as well as for a directed cycle containing \((w, v)\) without \((v, w)\). 

These searches take $\mathcal{O}(\overline{N}|\mathcal{A}|)$ time, where $\overline{N}$ is the number of candidate arcs potentially yielding false negatives. However, as previously mentioned, the number of remaining candidates is typically much smaller, and the size of each subgraph $D(\mathcal{V}_i)$ is usually smaller than that of $D$, which makes this search efficient in practice.

\section{Potential Selection for Reduced-cost Bound Tightening}\label{sec:basis-selection-for-reduced-cost-bound-tightening}
This appendix discusses potential selection for the NSA solutions used in reduced-cost bound tightening. Note that for the same primal solution \( \vlr \), there may exist multiple NSA bases due to degeneracy, which in turn lead to multiple dual solutions \( \vpi \) satisfying the complementary slackness conditions with \( \vlr \). Furthermore, a given dual solution \( \vpi \) may not be the most effective for tightening the bounds of a specific arc \( (v, w) \). Since \( \cvw = c_{vw} + \vpi_v - \vpi_w \), minimizing or maximizing \(\vpi_v-\vpi_w\) over dual solutions satisfying complementary slackness with \(\vlr\) yields the minimum or maximum reduced cost, respectively.

Computing such dual solutions is not straightforward. We are not aware of an efficient method to determine them for all arcs. Let \(\mathcal{V}^{+}\) be the set of vertices incident to positive-flow arcs in \(\vlr\), after restoring the original lower bounds and flows. However, we next describe how to efficiently find better dual solutions to fix each arc \( (v, w) \notin \mathcal{A}(\mathcal{V}^{+}) \), while keeping the potentials on \(\mathcal{V}^{+}\) fixed.

Let \(\vpi'\) be the restriction of the optimal potentials returned by the NSA to \(\mathcal{V}^{+}\). We retain some flexibility when extending \( \vpi' \) to a full dual solution \( \vpi \) for \( \mathcal{V} \). The procedure outlined in Section~\ref{sec:improving-row-generation-performance} can be applied to extend \( \vpi' \) to \( \vpi \) by minimizing \( \vpi_v \) for all \( v \), while preserving the potentials from \( \vpi' \). This is done by computing the potentials in reverse topological order.

Conversely, we can apply a similar procedure to maximize the potentials, by computing them in topological order. As a result, we obtain two dual solutions: \( \vpi^1 \) and \( \vpi^2 \), which respectively minimize and maximize the potentials for $v \in \mathcal{V} \setminus \mathcal{V}^{+}$, while ensuring that \( \vpi^1_v = \vpi^2_v = \vpi'_v \) for all \( v \in \mathcal{V}^{+} \).

Now, consider an arc \( (v, w) \notin \mathcal{A}(\mathcal{V}^{+}) \). Note that \( \vlr_{vw} = 0 \), as at least one endpoint lies outside \(\mathcal{V}^{+}\). To maximize the likelihood of fixing arc \( (v, w) \), we seek a dual solution \( \vpi^3 \) that maximizes \( \vpi^3_v \) and minimizes \( \vpi^3_w \). We construct \( \vpi^3 \) by setting \( \vpi^3_x = \vpi^2_x \) for all vertices \( x \leq v \), and \( \vpi^3_x = \vpi^1_x \) otherwise.

Observe that \( \vpi^3 \) is a feasible solution, since the potentials of all vertices \( w \in \mathcal{V}^{+} \) are the same in \( \vpi^1 \) and \( \vpi^2 \), and therefore all arcs \( (x, z) \in \mathcal{A}(\mathcal{V}^{+}) \) have identical reduced costs. Arcs \((x,z)\notin\mathcal{A}(\mathcal{V}^{+})\) whose endpoints are on the same side of \(v\) inherit their reduced costs from \(\vpi^1\) or \(\vpi^2\). For arcs \((x,z)\notin\mathcal{A}(\mathcal{V}^{+})\) with \(x\leq v\) and \(z>v\), the reduced costs can only increase relative to either extension. Since these arcs have zero flow, increasing their reduced costs preserves complementary slackness.

Importantly, it is not necessary to explicitly construct \( \vpi^3 \), since we can compute the reduced cost of \( (v, w) \) directly as
\[
\overline{c}^{\vpi^3}_{vw} = c_{vw} + \vpi^2_v - \vpi^1_w.
\]
As computing \( \vpi^1 \) and \( \vpi^2 \) takes linear time with respect to the graph size, and each reduced cost can be evaluated in \( \mathcal{O}(1) \), this arc-fixing procedure runs in \( \mathcal{O}(|\mathcal{A}|) \).

\section{Sensitivity Feature Analysis}\label{sec:sensitivity-analysis}
We first evaluate the impact of disabling selected components of the algorithm. Not all components can be isolated easily. For instance, the CR solution is used as a warm start for the LR, and the LR solution is used to compute the average primal solution that guides the branching scheme. Conversely, some components are too basic to yield a clearly perceptible running time reduction when disabled, such as single-item completion.

For brevity, we use the following abbreviations: CRB for circulation-relaxation bound tightening, RCF for reduced-cost fixing, PIC for pair-item completion, DFFF for DFF fixing, AIS for the AI solver, and Heur for the primal heuristics. The latter includes CNS, the AI solver, and the Lagrangian-based heuristics, but excludes the constructive ones. The best values for each line are highlighted in bold.

Table~\ref{tab:feature-ablation-summary} reports, for each benchmark class, the number of instances solved to optimality and the average running time obtained when these components are disabled, using a time limit of 600 seconds. Each ``No-'' column reports the results obtained when the indicated component is disabled; ``No-CRB-RCF'' disables both CRB and RCF\@. In addition, ``No-CNS'' disables only the CNS metaheuristic, whereas ``No-Heur'' disables all primal heuristics except the constructive heuristics. The final two rows report the total number of instances solved to optimality and the overall average running time across all 6105 instances, computed from the reported class means weighted by the number of instances in each class. Each contribution is capped at 600 seconds.

\begin{table}[ht!]
\centering
\setlength{\tabcolsep}{2.8pt}
\caption{Performance summary for the feature ablation experiments.}
\label{tab:feature-ablation-summary}
\vspace{0.5em}
\resizebox{\textwidth}{!}{%
\begin{tabular}{llrrrrrrrrr}
\toprule
Class & Metric & Full & No-CRB & No-RCF & No-CRB-RCF & No-PIC & No-DFFF & No-CNS & No-AIS & No-Heur \\
\midrule

AI 202 & Opt & \textbf{50} & \textbf{50} & \textbf{50} & \textbf{50} & \textbf{50}  & \textbf{50} & \textbf{50} & \textbf{50} & \textbf{50} \\
AI 202 & Time & 0.065 & 0.065 & 0.065 & 0.065 & 0.273  & 0.065 & \textbf{0.055} & 48.996 & 45.740 \\
AI 403 & Opt & \textbf{50} & \textbf{50} & \textbf{50} & \textbf{50} & 49  & \textbf{50} & \textbf{50} & 34 & 34 \\
AI 403 & Time & 5.632 & 5.906 & \textbf{2.095} & 2.110 & 12.247  & 7.834 & 7.023 & 206.103 & 235.592 \\
AI 601 & Opt & \textbf{50} & \textbf{50} & \textbf{50} & \textbf{50} & 48  & \textbf{50} & \textbf{50} & 30 & 27 \\
AI 601 & Time & 2.179 & \textbf{2.102} & 2.173 & 2.270 & 24.866  & 2.120 & 2.214 & 259.916 & 356.114 \\
AI 802 & Opt & \textbf{50} & \textbf{50} & \textbf{50} & \textbf{50} & \textbf{50}  & \textbf{50} & \textbf{50} & 33 & 20 \\
AI 802 & Time & \textbf{2.658} & 2.760 & 2.778 & 2.661 & 2.712  & 2.659 & 2.680 & 291.433 & 475.473 \\
AI 1003 & Opt & \textbf{50} & 49 & \textbf{50} & 49 & 49  & \textbf{50} & \textbf{50} & 33 & 6 \\
AI 1003 & Time & 17.984 & 17.989 & 16.631 & 18.045 & 18.123  & 15.988 & \textbf{15.882} & 384.041 & 587.316 \\
\midrule

ANI 201 & Opt & \textbf{50} & \textbf{50} & \textbf{50} & \textbf{50} & \textbf{50}  & \textbf{50} & \textbf{50} & \textbf{50} & \textbf{50} \\
ANI 201 & Time & 1.152 & 1.143 & 1.764 & 1.773 & 20.870  & 1.154 & 0.658 & 0.697 & \textbf{0.184} \\
ANI 402 & Opt & \textbf{50} & \textbf{50} & \textbf{50} & \textbf{50} & 32  & \textbf{50} & \textbf{50} & \textbf{50} & \textbf{50} \\
ANI 402 & Time & 6.833 & 6.933 & 16.875 & 17.143 & 396.577  & 6.727 & 6.190 & 6.175 & \textbf{5.926} \\
ANI 600 & Opt & \textbf{50} & \textbf{50} & \textbf{50} & \textbf{50} & 0  & \textbf{50} & \textbf{50} & \textbf{50} & \textbf{50} \\
ANI 600 & Time & 28.792 & 28.883 & 75.649 & 78.154 & 600.000  & 28.439 & 26.998 & 27.830 & \textbf{26.230} \\
ANI 801 & Opt & \textbf{50} & \textbf{50} & \textbf{50} & \textbf{50} & 0  & \textbf{50} & \textbf{50} & \textbf{50} & \textbf{50} \\
ANI 801 & Time & 88.461 & 89.199 & 190.492 & 186.792 & 600.000  & 89.811 & 91.662 & 92.551 & \textbf{85.853} \\
ANI 1002 & Opt & \textbf{50} & \textbf{50} & 46 & 46 & 0  & \textbf{50} & \textbf{50} & \textbf{50} & \textbf{50} \\
ANI 1002 & Time & 218.360 & 216.546 & 332.713 & 320.285 & 600.000  & 221.576 & 217.555 & 219.230 & \textbf{215.301} \\
\midrule

Falkenauer T & Opt & \textbf{80} & \textbf{80} & \textbf{80} & \textbf{80} & \textbf{80}  & \textbf{80} & \textbf{80} & \textbf{80} & \textbf{80} \\
Falkenauer T & Time & \textbf{0.053} & \textbf{0.053} & \textbf{0.053} & \textbf{0.053} & \textbf{0.053}  & \textbf{0.053} & 0.257 & \textbf{0.053} & 12.031 \\
Falkenauer U & Opt & \textbf{80} & \textbf{80} & \textbf{80} & \textbf{80} & \textbf{80}  & \textbf{80} & \textbf{80} & \textbf{80} & \textbf{80} \\
Falkenauer U & Time & \textbf{0.008} & \textbf{0.008} & \textbf{0.008} & \textbf{0.008} & \textbf{0.008}  & \textbf{0.008} & 0.135 & \textbf{0.008} & 8.316 \\
Hard & Opt & \textbf{28} & \textbf{28} & 27 & 27 & \textbf{28}  & \textbf{28} & \textbf{28} & \textbf{28} & \textbf{28} \\
Hard & Time & 32.671 & 38.001 & 102.082 & 94.297 & \textbf{25.489}  & 30.610 & 39.557 & 30.476 & 44.256 \\
Random & Opt & \textbf{3840} & \textbf{3840} & 3836 & 3836 & \textbf{3840}  & 3838 & 3833 & \textbf{3840} & 3813 \\
Random & Time & 0.482 & \textbf{0.462} & 1.147 & 1.061 & 0.506  & 0.700 & 6.089 & 0.493 & 12.730 \\
Scholl & Opt & \textbf{1210} & \textbf{1210} & \textbf{1210} & \textbf{1210} & \textbf{1210}  & \textbf{1210} & 1207 & \textbf{1210} & 1171 \\
Scholl & Time & \textbf{0.118} & \textbf{0.118} & 0.121 & 0.120 & \textbf{0.118}  & 0.123 & 2.207 & \textbf{0.118} & 26.722 \\
Schwerin & Opt & \textbf{200} & \textbf{200} & \textbf{200} & \textbf{200} & \textbf{200}  & \textbf{200} & \textbf{200} & \textbf{200} & 194 \\
Schwerin & Time & 0.038 & 0.038 & 0.048 & 0.045 & 0.038  & \textbf{0.032} & 0.711 & 0.039 & 62.859 \\
Waescher & Opt & \textbf{17} & \textbf{17} & \textbf{17} & \textbf{17} & \textbf{17}  & \textbf{17} & \textbf{17} & \textbf{17} & 9 \\
Waescher & Time & 1.412 & \textbf{1.329} & 19.241 & 17.892 & 1.527  & 1.367 & 17.146 & 1.389 & 355.145 \\
\midrule

SSTriplets 216 & Opt & 0 & 0 & \textbf{1} & \textbf{1} & 0  & 0 & \textbf{1} & 0 & \textbf{1} \\
SSTriplets 216 & Time & 600.000 & 600.000 & 594.870 & \textbf{594.721} & 600.000  & 600.000 & 597.224 & 600.000 & 595.763 \\
SSTriplets 405 & Opt & \textbf{0} & \textbf{0} & \textbf{0} & \textbf{0} & \textbf{0}  & \textbf{0} & \textbf{0} & \textbf{0} & \textbf{0} \\
SSTriplets 405 & Time & \textbf{600.000} & \textbf{600.000} & \textbf{600.000} & \textbf{600.000} & \textbf{600.000}  & \textbf{600.000} & \textbf{600.000} & \textbf{600.000} & \textbf{600.000} \\
SSTriplets 648 & Opt & \textbf{0} & \textbf{0} & \textbf{0} & \textbf{0} & \textbf{0}  & \textbf{0} & \textbf{0} & \textbf{0} & \textbf{0} \\
SSTriplets 648 & Time & \textbf{600.000} & \textbf{600.000} & \textbf{600.000} & \textbf{600.000} & \textbf{600.000}  & \textbf{600.000} & \textbf{600.000} & \textbf{600.000} & \textbf{600.000} \\
\midrule
Overall & Opt & \textbf{5955} & 5954 & 5947 & 5946 & 5783 & 5953 & 5946 & 5885 & 5763 \\
Overall & Time & \textbf{18.272} & 18.279 & 21.221 & 21.029 & 33.844 & 18.435 & 22.282 & 27.809 & 48.185 \\
\bottomrule
\end{tabular}
}
\end{table}

Overall, the full configuration is among the most stable variants: it solves all AI and ANI instances, all Falkenauer, Hard, Scholl, Schwerin, and Waescher instances, and all Random instances.

Disabling CRB alone has little effect on most classes. In contrast, disabling RCF causes substantial losses on the larger ANI instances and on some classical classes, such as Hard and Random. Disabling CRB and RCF together has a similar effect on Hard and Random and leaves one additional AI 1003 instance unsolved. Thus, although RCF appears to be the stronger component, CRB still provides useful strengthening.

Disabling PIC is most damaging on the ANI instances: from ANI 402 onward, it leads to many time-limit runs and solves no instances in ANI 600, ANI 801, and ANI 1002. DFFF\@ has a more localized effect, but it is responsible for closing two additional Random instances. The CNS ablation shows that this metaheuristic closes seven Random instances and three Scholl instances.

As expected, disabling AIS primarily affects the AI classes, where the number of solved instances drops sharply for AI 403--AI 1003, but has little effect on the ANI and classical benchmark classes. Finally, disabling all non-constructive primal heuristics yields the broadest deterioration, leaving additional Random, Scholl, and Schwerin instances unsolved. Thus, the heuristics are important for robustness across heterogeneous benchmark sets, even though their overhead is not uniformly beneficial for every family.

Table~\ref{tab:technique-summary-full} complements our analysis by reporting how often the main techniques contribute in the full algorithm configuration. We omit the AI and SSTriplets classes from this detailed breakdown to focus on the families where the generic components are most informative. Combinatorial arc-bound tightening, fixed-path extraction, and the removal of unreachable vertices and arcs correspond to the basic fixing rules in Section~\ref{sec:basic-network-fixing-rules}. Statistics are reported separately for the root node and the search tree.

The columns ``Calls'' and ``Prunes'' report, respectively, how many times each feature is invoked and how many times it closes the current CB\&B node, either by proving infeasibility or, in the case of a heuristic, by finding a feasible solution. The columns ``LB fixes'', ``UB fixes'', and ``Path fixes'' count lower-bound tightenings, upper-bound tightenings, and fixed paths, respectively. All values are summed over the instances in each class. For compactness, we omit a technique from a class whenever it is never called or never contributes in that class.

\begin{landscape}
\begingroup
\footnotesize
\setlength{\tabcolsep}{4pt}
\renewcommand{\arraystretch}{1.0}
\begin{longtable}{@{}>{\raggedright\arraybackslash}p{48pt}lrrrrrrrrrr@{}}
\caption{Technique summary for the full variant.}
\label{tab:technique-summary-full}\\
\toprule
& & \multicolumn{5}{c}{Root} & \multicolumn{5}{c}{Tree} \\
\cmidrule(lr){3-7}\cmidrule(lr){8-12}
Class & Technique
& \shortstack{Calls} & \shortstack{Prunes} & \shortstack{LB\\fixes} & \shortstack{UB\\fixes} & \shortstack{Path\\fixes}
& \shortstack{Calls} & \shortstack{Prunes} & \shortstack{LB\\fixes} & \shortstack{UB\\fixes} & \shortstack{Path\\fixes} \\
\midrule
\endfirsthead

\caption[]{Technique summary for the full variant (continued).}\\
\toprule
& & \multicolumn{5}{c}{Root} & \multicolumn{5}{c}{Tree} \\
\cmidrule(lr){3-7}\cmidrule(lr){8-12}
Class & Technique
& \shortstack{Calls} & \shortstack{Prunes} & \shortstack{LB\\fixes} & \shortstack{UB\\fixes} & \shortstack{Path\\fixes}
& \shortstack{Calls} & \shortstack{Prunes} & \shortstack{LB\\fixes} & \shortstack{UB\\fixes} & \shortstack{Path\\fixes} \\
\midrule
\endhead
ANI 201 & Comb. Tightening & 865 & 0 & 3308 & 2783931 & 0 & -- & -- & -- & -- & -- \\
ANI 201 & Mandatory-item path fixing & 491 & 0 & 0 & 70467 & 0 & -- & -- & -- & -- & -- \\
ANI 201 & Pair-item completion & 2967 & 0 & 0 & 0 & 3100 & -- & -- & -- & -- & -- \\
ANI 201 & DFF path fixing & 238 & 0 & 0 & 6888 & 0 & -- & -- & -- & -- & -- \\
ANI 201 & Bound propagation & 231 & 0 & 232 & 15922 & 0 & -- & -- & -- & -- & -- \\
ANI 201 & CR-based bound tight. & 93 & 0 & 0 & 52 & 0 & -- & -- & -- & -- & -- \\
ANI 201 & Lagrangian relax. & 50 & 50 & 36 & 31315 & 0 & -- & -- & -- & -- & -- \\
ANI 201 & Reduced-cost fixing & 452 & 1 & 36 & 34971 & 0 & -- & -- & -- & -- & -- \\
\midrule
ANI 402 & Comb. Tightening & 750 & 0 & 6652 & 24473487 & 0 & -- & -- & -- & -- & -- \\
ANI 402 & Mandatory-item path fixing & 421 & 0 & 0 & 252343 & 0 & -- & -- & -- & -- & -- \\
ANI 402 & Pair-item completion & 5755 & 0 & 0 & 0 & 6450 & -- & -- & -- & -- & -- \\
ANI 402 & Bound propagation & 192 & 0 & 215 & 28024 & 0 & -- & -- & -- & -- & -- \\
ANI 402 & CR-based bound tight. & 84 & 0 & 0 & 64 & 0 & -- & -- & -- & -- & -- \\
ANI 402 & Lagrangian relax. & 50 & 50 & 53 & 86791 & 0 & -- & -- & -- & -- & -- \\
ANI 402 & Reduced-cost fixing & 388 & 2 & 53 & 98761 & 0 & -- & -- & -- & -- & -- \\
\midrule
ANI 600 & Comb. Tightening & 730 & 0 & 9961 & 81715195 & 0 & -- & -- & -- & -- & -- \\
ANI 600 & Mandatory-item path fixing & 405 & 0 & 0 & 719041 & 0 & -- & -- & -- & -- & -- \\
ANI 600 & Pair-item completion & 8350 & 0 & 0 & 0 & 9750 & -- & -- & -- & -- & -- \\
ANI 600 & Bound propagation & 182 & 0 & 216 & 28960 & 0 & -- & -- & -- & -- & -- \\
ANI 600 & CR-based bound tight. & 86 & 0 & 0 & 69 & 0 & -- & -- & -- & -- & -- \\
ANI 600 & Lagrangian relax. & 50 & 50 & 49 & 105059 & 0 & -- & -- & -- & -- & -- \\
ANI 600 & Reduced-cost fixing & 393 & 0 & 49 & 117808 & 0 & -- & -- & -- & -- & -- \\
\midrule
ANI 801 & Comb. Tightening & 740 & 0 & 13307 & 235643107 & 0 & -- & -- & -- & -- & -- \\
ANI 801 & Mandatory-item path fixing & 409 & 0 & 0 & 1437075 & 0 & -- & -- & -- & -- & -- \\
ANI 801 & Pair-item completion & 10998 & 0 & 0 & 0 & 13100 & -- & -- & -- & -- & -- \\
ANI 801 & Bound propagation & 185 & 0 & 213 & 30958 & 0 & -- & -- & -- & -- & -- \\
ANI 801 & CR-based bound tight. & 88 & 0 & 0 & 70 & 0 & -- & -- & -- & -- & -- \\
ANI 801 & Lagrangian relax. & 50 & 50 & 37 & 105195 & 0 & -- & -- & -- & -- & -- \\
ANI 801 & Reduced-cost fixing & 391 & 0 & 37 & 118205 & 0 & -- & -- & -- & -- & -- \\
\midrule
ANI 1002 & Comb. Tightening & 699 & 0 & 16650 & 589906873 & 0 & -- & -- & -- & -- & -- \\
ANI 1002 & Mandatory-item path fixing & 378 & 0 & 0 & 2784294 & 0 & -- & -- & -- & -- & -- \\
ANI 1002 & Pair-item completion & 13459 & 0 & 0 & 0 & 16448 & -- & -- & -- & -- & -- \\
ANI 1002 & Bound propagation & 168 & 0 & 205 & 34248 & 0 & -- & -- & -- & -- & -- \\
ANI 1002 & CR-based bound tight. & 94 & 0 & 0 & 86 & 0 & -- & -- & -- & -- & -- \\
ANI 1002 & Lagrangian relax. & 50 & 50 & 53 & 151593 & 0 & -- & -- & -- & -- & -- \\
ANI 1002 & Reduced-cost fixing & 389 & 0 & 53 & 171068 & 0 & -- & -- & -- & -- & -- \\
\midrule
Falkenauer T & Comb. Tightening & 44 & 0 & 105 & 18 & 0 & -- & -- & -- & -- & -- \\
Falkenauer T & Fixed-path Extrac. & 32 & 0 & 0 & 21 & 3 & -- & -- & -- & -- & -- \\
Falkenauer T & Mandatory-item path fixing & 22 & 0 & 0 & 41 & 0 & -- & -- & -- & -- & -- \\
Falkenauer T & Single-item completion & 19 & 0 & 0 & 0 & 1 & -- & -- & -- & -- & -- \\
Falkenauer T & Pair-item completion & 20 & 0 & 0 & 0 & 2 & -- & -- & -- & -- & -- \\
Falkenauer T & Bound propagation & 16 & 0 & 114 & 179 & 0 & -- & -- & -- & -- & -- \\
Falkenauer T & Lagrangian relax. & 4 & 4 & 0 & 223 & 35 & -- & -- & -- & -- & -- \\
Falkenauer T & Reduced-cost fixing & 66 & 0 & 11 & 58 & 0 & -- & -- & -- & -- & -- \\
Falkenauer T & LR demand-repair & 2 & 2 & 0 & 0 & 0 & -- & -- & -- & -- & -- \\
\midrule
Hard & Comb. Tightening & 564 & 0 & 931 & 311 & 0 & 15310 & 27 & 1720 & 14263 & 0 \\
Hard & Fixed-path Extrac. & 502 & 0 & 0 & 14 & 2 & 11398 & 0 & 0 & 6668 & 1010 \\
Hard & Unreach. verts. \& arcs & 500 & 0 & 0 & 0 & 0 & 10574 & 62 & 0 & 0 & 0 \\
Hard & Mandatory-item path fixing & 362 & 0 & 0 & 17835 & 0 & 6675 & 1 & 0 & 5762 & 0 \\
Hard & Single-item completion & 245 & 0 & 0 & 0 & 17 & 5884 & 0 & 0 & 0 & 1007 \\
Hard & Pair-item completion & 255 & 0 & 0 & 0 & 19 & 6098 & 1 & 0 & 0 & 1408 \\
Hard & DFF path fixing & 226 & 0 & 0 & 35626 & 0 & 4348 & 0 & 0 & 4 & 0 \\
Hard & Bound propagation & 223 & 0 & 963 & 22601 & 0 & 4346 & 2 & 2630 & 14642 & 0 \\
Hard & CR-based bound tight. & 118 & 0 & 0 & 1 & 0 & 2428 & 0 & 3 & 240 & 0 \\
Hard & Lagrangian relax. & 117 & 1 & 46 & 346732 & 0 & 2391 & 593 & 9408 & 405128 & 0 \\
Hard & Reduced-cost fixing & 23289 & 0 & 46 & 442525 & 0 & 1592022 & 106 & 9019 & 410053 & 0 \\
Hard & LR greedy heuristic & 23290 & 0 & 0 & 0 & 0 & 1592509 & 1 & 0 & 0 & 0 \\
Hard & LR demand-repair & 117 & 0 & 0 & 0 & 0 & 2291 & 14 & 0 & 0 & 0 \\
\midrule
Random & Comb. Tightening & 4143 & 17 & 10563 & 2497 & 0 & 6553 & 82 & 98 & 16270 & 0 \\
Random & Fixed-path Extrac. & 3202 & 0 & 0 & 414 & 80 & 5285 & 0 & 0 & 1391 & 211 \\
Random & Unreach. verts. \& arcs & 3164 & 50 & 0 & 0 & 0 & 5091 & 4 & 0 & 0 & 0 \\
Random & Mandatory-item path fixing & 2617 & 1 & 0 & 322201 & 0 & 4279 & 0 & 0 & 30173 & 0 \\
Random & Single-item completion & 1755 & 0 & 0 & 0 & 68 & 3420 & 0 & 0 & 0 & 250 \\
Random & Pair-item completion & 1901 & 0 & 0 & 0 & 195 & 3430 & 1 & 0 & 0 & 221 \\
Random & DFF path fixing & 1667 & 64 & 0 & 82900 & 0 & 3079 & 16 & 0 & 800 & 0 \\
Random & Bound propagation & 1388 & 1 & 10519 & 208332 & 0 & 3063 & 0 & 839 & 47832 & 0 \\
Random & CR-based bound tight. & 524 & 0 & 0 & 23 & 0 & 1521 & 0 & 0 & 664 & 0 \\
Random & Lagrangian relax. & 505 & 331 & 651 & 1144715 & 0 & 1461 & 324 & 1404 & 1605929 & 0 \\
Random & Reduced-cost fixing & 44669 & 27 & 634 & 1702980 & 0 & 653961 & 50 & 1474 & 2334499 & 0 \\
Random & LR greedy heuristic & 44973 & 39 & 0 & 0 & 0 & 654235 & 2 & 0 & 0 & 0 \\
Random & LR demand-repair & 353 & 74 & 0 & 0 & 0 & 1412 & 33 & 0 & 0 & 0 \\
\midrule
Scholl & Comb. Tightening & 447 & 2 & 449 & 39 & 0 & -- & -- & -- & -- & -- \\
Scholl & Fixed-path Extrac. & 358 & 0 & 0 & 43 & 9 & -- & -- & -- & -- & -- \\
Scholl & Unreach. verts. \& arcs & 354 & 5 & 0 & 0 & 0 & -- & -- & -- & -- & -- \\
Scholl & Mandatory-item path fixing & 296 & 0 & 0 & 43578 & 0 & -- & -- & -- & -- & -- \\
Scholl & Single-item completion & 191 & 0 & 0 & 0 & 5 & -- & -- & -- & -- & -- \\
Scholl & Pair-item completion & 188 & 0 & 0 & 0 & 2 & -- & -- & -- & -- & -- \\
Scholl & DFF path fixing & 184 & 11 & 0 & 5374 & 0 & -- & -- & -- & -- & -- \\
Scholl & Bound propagation & 137 & 0 & 370 & 52842 & 0 & -- & -- & -- & -- & -- \\
Scholl & CR-based bound tight. & 56 & 0 & 0 & 1 & 0 & -- & -- & -- & -- & -- \\
Scholl & Lagrangian relax. & 55 & 54 & 63 & 32586 & 0 & -- & -- & -- & -- & -- \\
Scholl & Reduced-cost fixing & 1783 & 6 & 52 & 40710 & 0 & -- & -- & -- & -- & -- \\
Scholl & LR greedy heuristic & 1831 & 3 & 0 & 0 & 0 & -- & -- & -- & -- & -- \\
Scholl & LR demand-repair & 42 & 27 & 0 & 0 & 0 & -- & -- & -- & -- & -- \\
\midrule
Schwerin & Comb. Tightening & 42 & 0 & 5 & 0 & 0 & -- & -- & -- & -- & -- \\
Schwerin & Mandatory-item path fixing & 36 & 0 & 0 & 6115 & 0 & -- & -- & -- & -- & -- \\
Schwerin & DFF path fixing & 22 & 0 & 0 & 16 & 0 & -- & -- & -- & -- & -- \\
Schwerin & Bound propagation & 16 & 0 & 12 & 10625 & 0 & -- & -- & -- & -- & -- \\
Schwerin & Lagrangian relax. & 8 & 7 & 0 & 8947 & 0 & -- & -- & -- & -- & -- \\
Schwerin & Reduced-cost fixing & 340 & 0 & 0 & 11771 & 0 & -- & -- & -- & -- & -- \\
Schwerin & LR demand-repair & 8 & 7 & 0 & 0 & 0 & -- & -- & -- & -- & -- \\
\midrule
Waescher & Comb. Tightening & 66 & 0 & 15 & 1 & 0 & 312 & 0 & 18 & 119 & 0 \\
Waescher & Fixed-path Extrac. & 55 & 0 & 0 & 0 & 0 & 253 & 0 & 0 & 31 & 3 \\
Waescher & Unreach. verts. \& arcs & 55 & 0 & 0 & 0 & 0 & 250 & 1 & 0 & 0 & 0 \\
Waescher & Mandatory-item path fixing & 39 & 0 & 0 & 14272 & 0 & 175 & 0 & 0 & 197 & 0 \\
Waescher & Single-item completion & 26 & 0 & 0 & 0 & 0 & 137 & 0 & 0 & 0 & 2 \\
Waescher & Pair-item completion & 26 & 0 & 0 & 0 & 0 & 143 & 0 & 0 & 0 & 9 \\
Waescher & Bound propagation & 26 & 0 & 19 & 14370 & 0 & 127 & 0 & 60 & 541 & 0 \\
Waescher & CR-based bound tight. & 14 & 0 & 0 & 0 & 0 & 58 & 0 & 2 & 26 & 0 \\
Waescher & Lagrangian relax. & 14 & 0 & 3 & 97718 & 0 & 55 & 14 & 86 & 11470 & 0 \\
Waescher & Reduced-cost fixing & 2800 & 0 & 3 & 181214 & 0 & 17049 & 1 & 83 & 11699 & 0 \\
Waescher & LR demand-repair & 14 & 0 & 0 & 0 & 0 & 51 & 1 & 0 & 0 & 0 \\
\bottomrule
\end{longtable}
\endgroup

\end{landscape}

The data in Table~\ref{tab:technique-summary-full} show that the techniques play distinct roles across the benchmark classes. On the ANI classes, Comb. Tightening is responsible for most upper-bound changes, while pair-item completion produces the largest numbers of path fixes. Mandatory-item path fixing, DFF path fixing, bound propagation, and reduced-cost fixing provide additional bound changes, whereas the Lagrangian relaxation is the main source of root-node prunes in these classes.

For the classical classes, several routines remain active in the search tree. In particular, the Lagrangian relaxation and reduced-cost fixing generate substantial numbers of bound changes and prunes on Hard and Random instances. The Basic Fixing Rules, pair-item completion, and single-item completion contribute complementary path and bound fixings, while the LR heuristics occasionally close nodes by finding feasible solutions. Thus, the table indicates that the procedures are complementary: some primarily reduce the root network, whereas others continue to strengthen or solve nodes after branching.

\end{document}